\documentclass[a4paper,13pt,oneside,onecolumn,preprint,sort&compress]{elsarticle}
\usepackage{booktabs}
\usepackage{float}	
\usepackage{dsfont}
\usepackage{varwidth}
\usepackage{setspace}	
\usepackage{amsmath}
\usepackage{amssymb}
\usepackage{graphicx}
\usepackage{subfigure}
\usepackage{booktabs}
\usepackage{algorithmicx}
\usepackage[ruled]{algorithm}
\usepackage{algcompatible}
\usepackage{algpseudocode}
\usepackage{graphicx}
\usepackage{epic}
\usepackage{bm}
\usepackage[centerlast]{caption2}
\usepackage{subfigure}
\usepackage[colorlinks, linkcolor=blue, citecolor=red]{hyperref}
\DeclareMathOperator*{\Minimize}{minimize}
\DeclareMathOperator*{\Argmin}{argmin}

\numberwithin{equation}{section}
\usepackage[usenames]{color}
\newtheorem{theorem}{Theorem}[section]

\newtheorem{remark}[theorem]{Remark}

\begin{document}
\title {{\bf Kernel-based meshfree method for the Monge-Amp$\grave{\textrm{e}}$re \\ equation with optimal transport boundary condition}
}
\author {Zhiyong Liu\footnote{Corresponding author. (zhiyong@nxu.edu.cn)},
\ Haowei Liu,
\ and Qiuyan Xu
 \vspace{1mm}\\
 \begin{minipage}{15cm}
 \begin{center}
{ \small {
School of Mathematics  and Statistics,\\\
Ningxia University,\ Yinchuan,\ Ningxia,\ China}}\\
\end{center}
\vspace{-2cm}
\end{minipage}
}
\date{}
\maketitle
\begin{center}
\begin{minipage}{15cm}
{\small {\textbf{Abstract}:
We develop a kernel-based meshfree method for solving the Monge-Amp\textrm{$\grave{\textrm{e}}$}re equation with optimal transport boundary condition on the bounded domain and prove its convergence in the paper.
In terms of trial, we use the
radial basis functions (for example, Whittle-Mat$\acute{\textrm{e}}$rn-Sobolev kernels) which can reproduce $W^{\sigma,2}(\mathbb{R}^{d})$ to construct the finite dimensional approximate spaces.
It allows the easy construction
of approximation spaces in arbitrary dimensions with arbitrary smoothness and avoids the huge
workload caused by mesh-based methods at the same time.
In terms of testing, it just needs to take values
directly on the collocation points and greatly simplifies the difficulties caused by variation and integration.
Theoretically, we obtain $L^{2}$ error when the testing discretization is finer than the trial discretization.
The convergence rate depends on the regularity of the solution, the smoothness of the computing domain,
and the approximation of kernel-based trial spaces.}
\bigskip

\bigskip

 }
\end{minipage}
\end{center}

\section{Introduction}
\label{sec:1}
\subsection{\textbf{The Monge-Amp$\grave{\textrm{e}}$re equation}}
\begin{figure}[H]
\begin{minipage}[t]{0.5\textwidth}
\centering
\includegraphics[width=3.3 in]{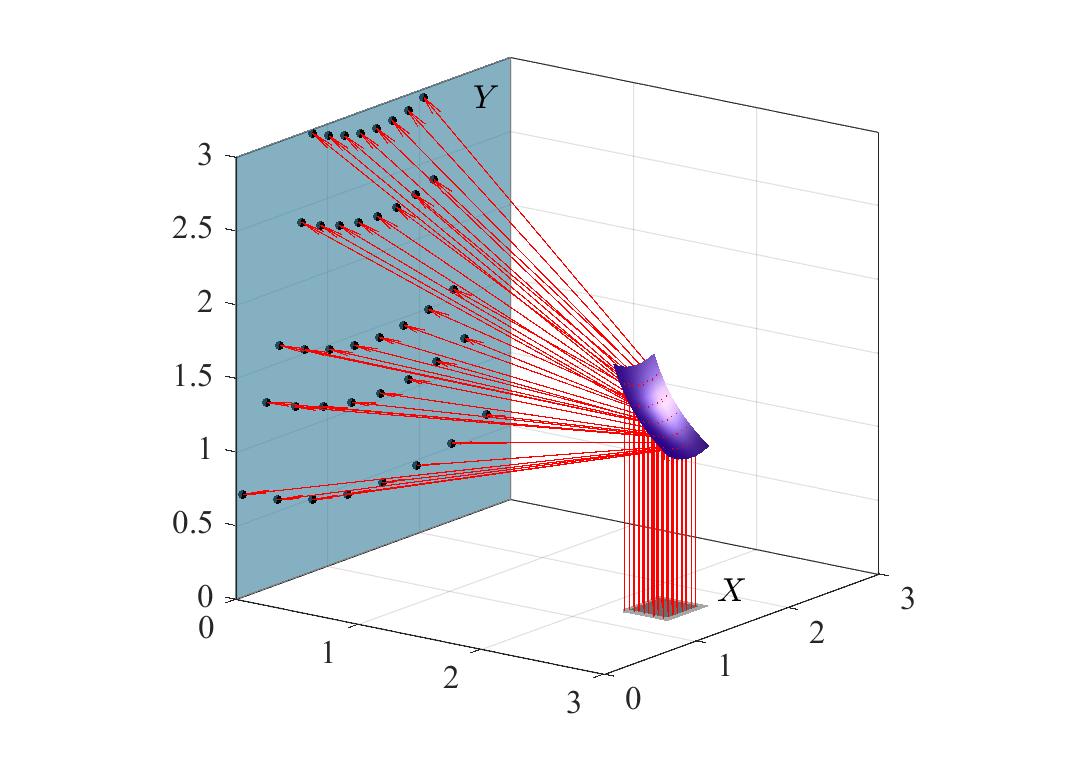}
\subfigure{(a) a reflector system}
\end{minipage}%
\begin{minipage}[t]{0.5\textwidth}
\centering
\includegraphics[width=3.5 in]{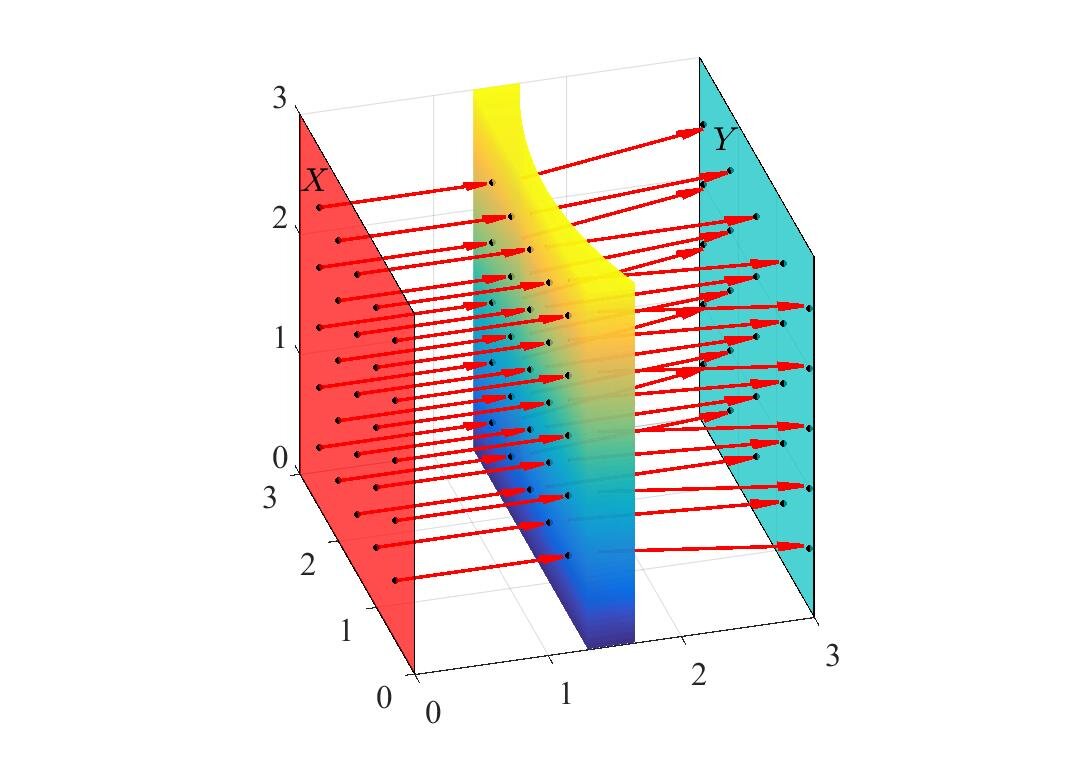}
\subfigure{(b) a lens system}
\end{minipage}%
\caption{Two optical systems: parallel light from a source domain $X$ is transferred to a target domain $Y$ by a reflector surface (left)
or a lens surface (right).} \label{opt}
\end{figure}

The problem of optimal transport dates back to 1781, at that time Monge proposed a study on finding the lowest-cost way of transporting a pile of materials from one location to another. This problem has recently led to a significant applications in areas such as probability, differential geometry, meteorology, medical imaging, cosmology, oceanography, economics, and the design of a reflector. In many applications, the optimal transport can be expressed as a fully nonlinear partial differential equation known as the Monge-Amp$\grave{\textrm{e}}$re equation
(see, e.g., \cite{de14,ev99,vi03}). For example, Fig.\ref{opt} shows two optical systems with a reflector or lens, a source domain $X$ and a target domain $Y$.
The goal of reflector or lens design is finding the shape and location of one surface which can convert a given source distribution into a desired target distribution. We denote the source distribution (emittance or intensity) as $f(\bm{x})$, $\bm{x}\in X$, while the target distribution (illuminance or intensity) is $g(\bm{y})$, $\bm{y}\in Y$. The optical map $\bm{m}: X\rightarrow Y$ connects $\bm{x}$ with $\bm{y}$ such that
$\bm{y}=\bm{m}(\bm{x})$. Since all light emitted from any $A\subset X$ should reach its image set $\bm{m}(A)\subset Y$, then in the Cartesian coordinate this leads to the conservation
\begin{equation*}
\int_{A}f(\bm{x})\textrm{d}\bm{x}=\int_{\bm{m}(A)}g(\bm{y})\textrm{d}\bm{y}=\int_{A}g(\bm{m}(\bm{x}))\textrm{det}(D\bm{m}(\bm{x}))\textrm{d}\bm{x}.
\end{equation*}
We know from the arbitrariness of the set $A$ that
\begin{equation*}
\textrm{det}(D\bm{m}(\bm{x}))=\frac{f(\bm{x})}{g(\bm{m}(\bm{x}))}.
\end{equation*}
When considering the parallel source to far field (i.e. parallel-to-far-field reflector problem), the map $\bm{m}$  can be concretized as
$\bm{m}=\nabla u$. The function $u$ is the height or location of reflector. A more detailed survey regarding to the correlation between optical system and the
Monge-Amp$\grave{\textrm{e}}$re equation can be found in Prins \cite{prins14}, Romijn \cite{romi}, Yadav \cite{yad}, and van Roosmalen \cite{roo}.

Given $d\geq1$, two open and bounded domains $\Omega,\Omega^{*}\subseteq\mathbb{R}^{d}$, and two mass densities $f:\Omega\rightarrow\mathbb{R}$, $g:\Omega^{*}\rightarrow\mathbb{R}$, the Monge-Amp$\grave{\textrm{e}}$re equation consists of finding a function $u:\Omega\rightarrow\mathbb{R}$ satisfying
\begin{equation}\label{MA}
\det(D^{2}u(\bm{x}))=\frac{f(\bm{x})}{g(\nabla u(\bm{x}))},
\quad\quad \textrm{for}\ \bm{x}\in\Omega,
\end{equation}
subject to the transport condition
\begin{equation}\label{DBC}
\nabla u: \ \Omega\rightarrow \Omega^{*},
\end{equation}
and the convexity constraint
\begin{equation}\label{C}
u \ \textrm{is convex}.
\end{equation}
Where $\nabla u$ and $D^{2}u$ denote the gradient vector and Hessian matrix of $u$. The convex condition (\ref{C}) can be automatically guaranteed if the right side of (\ref{MA}) is a uniformly positive function, as a matter of course, which implies that the equation  is elliptic.
In particular, in the problem of $L^{2}$ optimal transport between convex domains $\Omega,\Omega^{*}\subseteq\mathbb{R}^{d}$ (see, e.g., \cite{bre91,tw09,ur97}), the condition
(\ref{DBC}) can be enforced by transport boundary condition
\begin{equation}\label{BC}
\nabla u:\  \partial\Omega\rightarrow \partial\Omega^{*}.
\end{equation}
\subsection{\textbf{Related works}}
The numerical solution of Monge-Amp$\grave{\textrm{e}}$re equation has always been an very active topic of research.
However, the early researches mainly focused on solving the problems with Dirichlet, Neumann, or periodic boundary conditions.
The early paper introducing the numerical solution of the Monge-Amp$\grave{\textrm{e}}$re equation is written by Oliker and
Prussner \cite{oliker}. It presented a discretization that converges to the generalized solution in two dimensions.
Subsequently, many excellent numerical methods have been proposed successively for solving the Monge-Amp$\grave{\textrm{e}}$re equation,
such as finite
difference methods \cite{bena10,boub24,froe11a,froe11b,loep,ober08} (including monotone or wide-stencil schemes, Newton-Raphson iteration et al.), finite element methods \cite{awa,brenner11,brenner12,brenner24,dean06a,dean06b,dean08,feng09,feng11,gal23,glow19,lak,nei10,noch19a,noch19b} (including penalty methods, mixed element methods, nonconforming element methods, operator-splitting methods, nonvariational finite element methods, least-squares approach, regularized discretization et al.), discontinuous Galerkin methods \cite{ng24}, and spline functions methods \cite{Lai,lee}.
In order to design a certain type of
numerical method which can avoid the tedious mesh generation and the domain integration and can be capable of
dealing with any irregular distribution of nodes, some
meshfree methods based on radial basis functions have been used to solving the Monge-Amp$\grave{\textrm{e}}$re equation in
\cite{bohmer19,liq,liu13a,liu13b,liu14,liu20,liu25} (including unsymmetric collocation, hierarchical radial basis functions methods, and multiscale methods).

The relatively less works have been developed on the numerical solution of the Monge-Amp$\grave{\textrm{e}}$re equation with the transport boundary condition. The greatest challenge lies in how to effectively discretize the transport condition (\ref{DBC}) or (\ref{BC}).
Benamou et al. \cite{bena00} proposed a fluid dynamic method by introducing time dimension and solving a parabolic problem coupled with
a periodic boundary. It led to a saddle-point problem which can be solved numerically. This approach has been further developed by Angenent et al. \cite{ang}, Haber et al. \cite{haber}, and Sulman et al. \cite{sulman}.
Several monotone and wide-stencil finite difference methods were introduced to solving the optimal transport problem by
Froese \cite{froe12a,froe12b}, and Benamou et al. \cite{bena14}.
Froese \cite{froe12a,froe12b} proposed a method for solving the transport problem by iteratively solving a
series of Monge-Amp$\grave{\textrm{e}}$re equation with approximate Neumann boundary conditions
\begin{equation*}
\nabla u^{k+1}(\bm{x})\cdot\bm{n}=\{\Argmin_{\bm{y}\in\partial\Omega^{*}} \|\bm{y}-\nabla u^{k}(\bm{x})\|^{2}_{2}\}\cdot \bm{n},
\quad \textrm{for} \ \bm{x}\in\partial\Omega.
\end{equation*}
In Benamou et al. \cite{bena14}, the transport condition was replaced with a Hamilton-Jacobi equation
\begin{equation*}
H(\nabla u(\bm{x}))=\textrm{dist}(\nabla u(\bm{x}),\partial\Omega^{*})=0,
\quad \textrm{for} \ \bm{x}\in\partial\Omega,
\end{equation*}
which has been used to construct new convergent finite difference schemes in
Benamou et al. \cite{bena18}, Bonnet et al. \cite{bonn22}, and Hamfeldt \cite{ham}.
However, these methods require that the target domain $\Omega^{*}$ must to be convex, which limits the practical applications such as
a problem of reflector design.

Some optimization algorithms for solving the optimal transport problem were developed by Prins et al. \cite{prins15} and Lindsey et al. \cite{lindsey}. In Prins et al. \cite{prins15}, the transport map $\bm{m}=\nabla u$ is computed by performing a least-squares iteration algorithm which minimizes
a weighted functional
\begin{equation*}
J(\bm{m},\bm{P},\bm{b}):=\frac{1-\alpha}{2}\oint_{\partial\Omega}|\bm{m}-\bm{b}|^{2}\textrm{d}\bm{s}+
\frac{\alpha}{2}\int_{\Omega}\|D\bm{m}-\bm{P}\|^{2}\textrm{d}\bm{x},
\end{equation*}
where
\begin{equation*}
\bm{P}\in\left\{\bm{P}\in [C^{1}(\Omega)]^{d\times d}_{\textrm{spsd}}:\det(\bm{P}(\bm{x}))=\frac{f(\bm{x})}{g(\bm{m}(\bm{x}))}\right\},
\end{equation*}
\begin{equation*}
\bm{b}\in\{\bm{b}\in [C^{1}(\partial\Omega)]^{d\times 1}:\bm{b}(\bm{x})\in\partial\Omega^{*}\quad \forall\bm{x}\in\partial\Omega\}.
\end{equation*}
This method has ability to solve transport problem with nonconvex target domain, but lacks any proof of convergence.
Lindsey et al. \cite{lindsey} described another optimization algorithm, which solves the optimization problems
\begin{equation*}
\Minimize_{\psi\in \mathcal{J}}\mathcal{F}(\psi):=\int_{\Omega}\max\left\{0,-\left(\det(D^{2}\psi(\bm{x}))\right)^{1/d}
+\left(\frac{f(\bm{x})}{g(\nabla \psi(\bm{x}))}\right)^{1/d}\right\}\textrm{d}\bm{x},
\end{equation*}
where
\begin{equation*}
\mathcal{J}=\{\psi\in C^{2}(\Omega): \psi \ \textrm{is convex}, \ \textrm{and }\ \nabla\psi(\Omega)\subseteq\Omega^{*}\}.
\end{equation*}
While it is expensive to implement numerically, the convergence has been proved.

Kawecki et al. \cite{kaw,kaw18} introduced a nonvariational finite element method for solving the Monge-Amp$\grave{\textrm{e}}$re equation with the transport boundary condition. By using the idea of Urbas \cite{ur97}, the target domain $\Omega^{*}$ was represented by a superlevel set of a concave
function $b:\mathbb{R}^{d}\rightarrow\mathbb{R}$ such that
\begin{equation}\label{boundary}
\Omega^{*}=\{\bm{z}\in\mathbb{R}^{d}:b(\bm{z})>0\},\quad \partial\Omega^{*}=\{\bm{z}\in\mathbb{R}^{d}:b(\bm{z})=0\}.
\end{equation}
Then the fully nonlinear Monge-Amp$\grave{\textrm{e}}$re equation was transformed into a sequence of elliptic equations in nondivergence form via a Newton-Raphson iteration algorithm of Loeper et al. \cite{loep}. This method can achieve better accuracy after using gradient recovery. However, the convergence theory of this method has not yet been proven.

\subsection{\textbf{Outline of the paper}}
The rest of the paper is organized as follows. We discuss the linearization of nonlinear problem (\ref{MA})-(\ref{DBC}) in Section 2.
Section 3 proves the regularity and the priori estimates of nonlinear problem and (modified) linearized problem. Section 4 provides a meshfree discretization of model problem, including kernel-based trial space and strongly testing. A stability analysis is given in Section 5. Section 6 proves the convergence theory of the proposed method. To show the efficiency and effectiveness
of kernel-based meshfree method and to validate our convergence theory, we provide several numerical examples in Section 7. Section 8 closes the paper with a simple conclusions.
\section{Linearization}
\label{p}
First we consider the linearization of the equation (\ref{MA})-(\ref{DBC}). According to Urbas \cite{ur97}, we can represent the second boundary (\ref{BC}) by introducing a superlevel set of a concave function $b$. Thus by constructing a nonlinear Nemitsky-type operator $\mathcal{F}$ and nonlinear boundary operator $\mathcal{B}$, the equation (\ref{MA})-(\ref{DBC}) can be rewritten as
\begin{align}
\mathcal{F}(u(\bm{x}))&:=\det(D^{2}u(\bm{x}))-\frac{f(\bm{x})}{g(\nabla u(\bm{x}))}=0,\quad \textrm{for}\ \bm{x}\in\Omega,
\label{fp1} \\[4pt]
\mathcal{B}(u(\bm{x}))&:=b(\nabla u(\bm{x}))=0,\quad \textrm{for}\ \bm{x}\in\partial\Omega.
\label{fp2}
\end{align}
By Lemma 4.3 of Kawecki et al. \cite{kaw} the operator $\mathcal{F}$ is elliptic on SPD($\mathbb{R}^{d}$) of symmetric positive definite linear
transformations of $\mathbb{R}^{d}$.

 For a given $v(\bm{x})$ around $u(\bm{x})$, by using the Newton-Raphson method of Loeper et al. \cite{loep} the equation (\ref{fp1})-(\ref{fp2}) can be transformed into finding a solution $w(\bm{x})$ of the linearized problem
\begin{align}
D\mathcal{F}(v(\bm{x}))(w(\bm{x}))+\mathcal{F}(v(\bm{x}))&=0,\quad \textrm{for}\ \bm{x}\in\Omega,
\label{ffp1} \\[4pt]
D\mathcal{B}(v(\bm{x}))(w(\bm{x}))+\mathcal{B}(v(\bm{x}))&=0,\quad \textrm{for}\ \bm{x}\in\partial\Omega.
\label{ffp2}
\end{align}
Where $w(\bm{x})=u(\bm{x})-v(\bm{x})$, $D\mathcal{F}$ and $D\mathcal{B}$ are the directional derivatives (or Gateaux derivatives) of $\mathcal{F}$ and $\mathcal{B}$ respectively, which can be explicitly computed as
\begin{align}
D\mathcal{F}(v(\bm{x}))(w(\bm{x}))&=\textrm{Cof}(D^{2}v(\bm{x})):D^{2}w(\bm{x})+\frac{f(\bm{x})\nabla g(\nabla v(\bm{x}))}
{[g(\nabla v(\bm{x}))]^{2}}
\cdot\nabla w(\bm{x}),
\label{fffp1} \\[4pt]
D\mathcal{B}(v(\bm{x}))(w(\bm{x}))&=\nabla b(\nabla v(\bm{x}))\cdot\nabla w(\bm{x}).
\label{fffp2}
\end{align}
The above symbols are interpreted as
\begin{equation*}
\bm{A}:\bm{B}=\textrm{trace}(\bm{A}^{T}\bm{B}),\quad \textrm{Cof}(\bm{A}):=(\det\bm{A})\bm{A}^{-1},\quad \textrm{for any}\ \bm{A}\in \textrm{SPD}(\mathbb{R}^{d})\ \textrm{and}\ \bm{B}\in\mathbb{R}^{d\times d}.
\end{equation*}
By introducing
\begin{align*}
&\bm{A}(\bm{x}):=\textrm{Cof}(D^{2}v(\bm{x})),\quad \bm{b}(\bm{x}):=\frac{f(\bm{x})\nabla g(\nabla v(\bm{x}))}
{[g(\nabla v(\bm{x}))]^{2}},\quad c(\bm{x}):=-\mathcal{F}(v(\bm{x})),\\[4pt]
&\bm{\beta}(\bm{x}):=\nabla b(\nabla v(\bm{x})),\quad \varphi(\bm{x}):=-\mathcal{B}(v(\bm{x})),
\end{align*}
we can rewrite (\ref{ffp1})-(\ref{ffp2}) in a more general form
\begin{align}
Lw:=\bm{A}(\bm{x}):D^{2}w(\bm{x})+\bm{b}(\bm{x})
\cdot\nabla w(\bm{x})&=c(\bm{x}),\quad \textrm{for}\ \bm{x}\in\Omega,
\label{gl1} \\[4pt]
Bw:=\bm{\beta}(\bm{x})\cdot\nabla w(\bm{x})&=\varphi(\bm{x}),\quad \textrm{for}\ \bm{x}\in\partial\Omega.
\label{gl2}
\end{align}
This is an oblique derivative problem in nondivergence form. We do not expect that this problem has a unique solution because this cannot be guaranteed even for nonlinear problem (\ref{MA})-(\ref{DBC}). But the existence (unique up to an additive constant) can be guaranteed in view of Theorem 6.31 of Gilbarg et al. \cite{gt} for smooth coefficients and Corollary 1.23 of Lieberman \cite{lie13} for measurable $L^{\infty}$ coefficients.

In order to ensure uniqueness of the linearized problem (\ref{gl1})-(\ref{gl2}), we instead solve an approximate oblique derivative problem of the form
\begin{align}
\tilde{L}\tilde{w}:=\bm{A}(\bm{x}):D^{2}\tilde{w}(\bm{x})+\bm{b}(\bm{x})
\cdot\nabla \tilde{w}(\bm{x})-\varepsilon\tilde{w}(\bm{x})&=c(\bm{x}),\quad \textrm{for}\ \bm{x}\in\Omega,
\label{agl1} \\[4pt]
B\tilde{w}:=\bm{\beta}(\bm{x})\cdot\nabla \tilde{w}(\bm{x})&=\varphi(\bm{x}),\quad \textrm{for}\ \bm{x}\in\partial\Omega.
\label{agl2}
\end{align}
Where a small constant $\varepsilon>0$ is added to ensure the equation has a unique solution.

Obviously, $\tilde{L}\tilde{w}=L\tilde{w}-\varepsilon\tilde{w}(\bm{x})$. We will prove that $\tilde{w}$ can approximate
the solution $w$ effectively when selecting a relatively small $\varepsilon$.

\section{Regularity and well-posedness}
\subsection{\textbf{The nonlinear problem}}
For the Monge-Amp$\grave{\textrm{e}}$re equation (\ref{MA})-(\ref{DBC}), some regularity results have been reported, for example,
in Caffarelli \cite{c92a,c92b,c96}, Urbas \cite{ur97}, Figalli et al. \cite{figa09}, Trudinger et al. \cite{tw09}, and Chen et al. \cite{chenw21}. In this paper, we cite a result from Urbas \cite{ur97}.
\begin{theorem}\label{ding31}
Let $\Omega,\Omega^{*}$ be uniformly convex domains in $\mathbb{R}^{d}$ with $\partial\Omega,\partial\Omega^{*}\in C^{2,1}$. Let
$f\in C^{1,1}(\bar{\Omega})$ and $g\in C^{1,1}(\bar{\Omega}^{*})$ be positive functions satisfying
\begin{equation*}
\int_{\Omega}f(\bm{x})\textrm{d}\bm{x}=\int_{\Omega^{*}}g(\bm{y})\textrm{d}\bm{y}.
\end{equation*}
Then the equation (\ref{MA})-(\ref{DBC}) (or (\ref{fp1})-(\ref{fp2})) has a convex solution $u^{*}$ belonging to $C^{3,\alpha}(\Omega)\cap C^{2,\alpha}(\bar{\Omega})$
for any $\alpha\in(0,1)$. And any two such solutions differ by a constant.
\end{theorem}
The regularity theory implies that the solution is more regular if $\partial\Omega,\partial\Omega^{*}$ and functions $f,g$ are more regular.
In the later discussion, we always assume that the conditions of Theorem \ref{ding31} are satisfied.
And we assume that the solution of the equations (\ref{fp1})-(\ref{fp2}) has the Sobolev regularity $u^{*}\in H^{\sigma}(\Omega)$
with $\sigma$ such that $\lfloor \sigma\rfloor>k+3+d/2$.

\subsection{\textbf{The linear problem (\ref{gl1})-(\ref{gl2})}}
Here we prove a priori estimates of the linearized problem (\ref{gl1})-(\ref{gl2}) in Sobolev space.
\begin{theorem}\label{32}
Let $\Omega$ be a bounded domain in $\mathbb{R}^{d}$ with $\partial\Omega \in C^{1,1}$.  Let $\bm{A}(\bm{x})$ be a symmetric uniformly positive definite matrix-valued function, i.e. there exists a constant $\lambda>0$ such that
\begin{equation}\label{ell}
\lambda|\bm{\xi}|^{2}\leq\bm{\xi}^{T}\bm{A}(\bm{x})\bm{\xi}\leq\lambda^{-1}|\bm{\xi}|^{2},\quad \forall \bm{x}\in\Omega,\ \bm{\xi}\in\mathbb{R}^{d}.
\end{equation}
Let $[\bm{A}(\bm{x})]_{ij},[\bm{b}(\bm{x})]_{j},c(\bm{x})\in C^{0}(\bar{\Omega})$. Let $[\bm{\beta}(\bm{x})]_{j},
\varphi(\bm{x})\in C^{0,1}(\partial\Omega)$. Let $p\in(0,\infty)$ and $1<s\leq p<\infty$ be arbitrary number.
Denote the unit inward normal vector of $\partial\Omega$ as $\bm{n}(\bm{x})=(n_{1}(\bm{x}),\ldots,n_{d}(\bm{x}))$. Suppose $\bm{\beta}(\bm{x})\cdot \bm{n}(\bm{x})\geq\kappa>0$ for a fixed constant $\kappa$ and $\forall \bm{x}\in \partial\Omega$.
Then if $w\in W^{2,s}(\Omega)$ satisfying $Lw\in L^{p}(\Omega)$ and $Bw\in W^{1-1/p,p}(\partial\Omega)$, we have $w\in W^{2,p}(\Omega)$ and
there exists a constant $C>0$ such that
\begin{equation}\label{gj0}
\|w\|_{W^{2,p}(\Omega)}\leq C\left\{\|w\|_{L^{p}(\Omega)}+\|Lw\|_{L^{p}(\Omega)}+\|Bw\|_{W^{1-1/p,p}(\partial\Omega)}\right\}.
\end{equation}
\end{theorem}
\textbf{Proof.} Here we will consider the worst case $s\leq p\leq d/2$ only. The remaining cases can be proved by a similar manner as below.
The proof is divided into two steps.

\textit{Step 1}: By defining some functions $[\tilde{\bm{A}}(\bm{x})]_{ij},[\tilde{\bm{b}}(\bm{x})]_{j}\in C^{0}(\bar{\Omega})$ and $\sigma(\bm{x})\in C^{0,1}(\partial\Omega)$,
we consider the solution of the following equation
\begin{align}
\tilde{L}u:=\tilde{\bm{A}}(\bm{x}):D^{2}u(\bm{x})+\tilde{\bm{b}}(\bm{x})
\cdot\nabla u(\bm{x})&=\tilde{c}(\bm{x}),\quad \textrm{for}\ \bm{x}\in\Omega,
\label{z1} \\[4pt]
\tilde{B}u:=\bm{\beta}(\bm{x})\cdot\nabla u(\bm{x})+\sigma(\bm{x})u(\bm{x})&=\psi(\bm{x}),\quad \textrm{for}\ \bm{x}\in\partial\Omega.
\label{z2}
\end{align}
According to Theorem 4.1 of Maugeri et al. \cite{mau}, if $\tilde{\bm{A}}$ is symmetric uniformly
positive definite and $\sigma(\bm{x})<0$, then the equation (\ref{z1})-(\ref{z2}) has a unique solution $u\in W^{2,p}(\Omega)$ for all
$\tilde{c}(\bm{x})\in L^{p}(\Omega)$ and $\psi(\bm{x})\in W^{1-1/p,p}(\partial\Omega)$. Obviously, $\tilde{L}u-\tilde{\bm{b}}(\bm{x})
\cdot\nabla u(\bm{x})\in L^{p}(\Omega)$ from our smoothness assumption. Thus, by using the estimate from Theorem 1.1 of Di Fazio et al. \cite{di} we have
\begin{align*}
\|u\|_{W^{2,p}(\Omega)}&\leq C\left\{\|u\|_{L^{p}(\Omega)}+\|\tilde{L}u-\tilde{\bm{b}}(\bm{x})
\cdot\nabla u(\bm{x})\|_{L^{p}(\Omega)}+\|\tilde{B}u\|_{W^{1-1/p,p}(\partial\Omega)}\right\}\\[4pt]
&\leq C\left\{\|u\|_{L^{p}(\Omega)}+\|\tilde{L}u\|_{L^{p}(\Omega)}+\|\tilde{\bm{b}}(\bm{x})
\cdot\nabla u(\bm{x})\|_{L^{p}(\Omega)}+\|\tilde{B}u\|_{W^{1-1/p,p}(\partial\Omega)}\right\}.
\end{align*}
Science $\tilde{\bm{b}}(\bm{x})$ is continuous, by using the Gagliardo-Nirenberg interpolation inequality (see, e.g. Theorem 5.12 of \cite{ad}) we have
\begin{equation*}
\|\tilde{\bm{b}}(\bm{x})
\cdot\nabla u(\bm{x})\|_{L^{p}(\Omega)}\leq C|u|_{W^{1,p}(\Omega)}\leq C
\left(\varepsilon|u|_{W^{1,p}(\Omega)}+C(\varepsilon)\|u\|_{L^{p}(\Omega)}\right)
\end{equation*}
with a constant $C>0$ and any $0<\varepsilon<\varepsilon_{0}$. Thus, by choosing appropriate $\varepsilon$ we have
\begin{equation*}
\|u\|_{W^{2,p}(\Omega)}\leq C\left\{\|u\|_{L^{p}(\Omega)}+\|\tilde{L}u\|_{L^{p}(\Omega)}+\|\tilde{B}u\|_{W^{1-1/p,p}(\partial\Omega)}\right\}.
\end{equation*}

\textit{Step 2}: By introducing a distance function $d(\bm{x})=\textrm{dist}(\bm{x},\partial\Omega)$, we can write the solution of the problem (\ref{gl1})-(\ref{gl2}) as $w(\bm{x})=\textrm{e}^{-d(\bm{x})}v(\bm{x})$. It is well known that $d(\bm{x})$ owns the regularity $d(\bm{x})\in C^{1,1}(\bar{\Omega})\equiv W^{2,\infty}(\Omega)$ and $\nabla d(\bm{x})=\bm{n}(\bm{x})$ (see, e.g. Gilbarg et al. \cite{gt}, Maugeri et al. \cite{mau}). Substituting $w(\bm{x})=\textrm{e}^{-d(\bm{x})}v(\bm{x})$ into (\ref{gl1})-(\ref{gl2}), we have
\begin{align}
\bm{A}(\bm{x}):D^{2}v(\bm{x})-2\bm{A}(\bm{x}):(\nabla d(\bm{x}))^{T}\cdot\nabla v(\bm{x})+\bm{b}(\bm{x})\cdot\nabla v(\bm{x})+C(v(\bm{x}))&=\textrm{e}^{d(\bm{x})}Lw,\quad \textrm{for}\ \bm{x}\in\Omega,
\label{zz1} \\[4pt]
\bm{\beta}(\bm{x})\cdot\nabla v(\bm{x})-(\bm{\beta}(\bm{x})\cdot\bm{n}(\bm{x}))v(\bm{x})&=\textrm{e}^{d(\bm{x})}Bw,\quad \textrm{for}\ \bm{x}\in\partial\Omega,
\label{zz2}
\end{align}
where $C(v(\bm{x})):=\bm{A}(\bm{x}):\left((\nabla d(\bm{x}))^{T}\cdot\nabla d(\bm{x})\right)v(\bm{x})-
\bm{A}(\bm{x}):\left(D^{2}d(\bm{x})\right)v(\bm{x})-\left(\bm{b}(\bm{x})
\cdot\nabla d(\bm{x})\right)v(\bm{x})$.

Since $w\in W^{2,s}(\Omega)$, the solution of (\ref{zz1})-(\ref{zz2}) satisfies $v\in W^{2,s}(\Omega)$. Obviously,
$\textrm{e}^{d(\bm{x})}Lw\in L^{p}(\Omega)$, $\textrm{e}^{d(\bm{x})}Bw\in W^{1-1/p,p}(\partial\Omega)$, and $-\bm{\beta}(\bm{x})\cdot\bm{n}(\bm{x})\leq-\kappa<0$. Then from the proof of \textit{\textbf{Step 1}}, we have $v\in W^{2,p}(\Omega)$
and
\begin{equation*}
\|v\|_{W^{2,p}(\Omega)}\leq C\left\{\|v\|_{L^{p}(\Omega)}+\|\textrm{e}^{d(\bm{x})}Lw\|_{L^{p}(\Omega)}+
\|\textrm{e}^{d(\bm{x})}Bw\|_{W^{1-1/p,p}(\partial\Omega)}\right\}.
\end{equation*}
Having in mind $w(\bm{x})=\textrm{e}^{-d(\bm{x})}v(\bm{x})$, we complete the proof. \quad\quad$\blacksquare$

\subsection{\textbf{The linear problem (\ref{agl1})-(\ref{agl2})}}
Since $\varepsilon>0$ and $\varepsilon\in C^{0}(\bar{\Omega})$, the equation (\ref{agl1})-(\ref{agl2}) has a unique solution according to Corollary 1.23 of Lieberman \cite{lie13}. The uniqueness assertion enables us to derive a priori estimate which is sharper than the estimate
(\ref{gj0}).
\begin{theorem}\label{33}
Let the assumptions of Theorem \ref{32} be fulfilled. And $\tilde{w}\in W^{2,p}(\Omega)$ is unique solution of (\ref{agl1})-(\ref{agl2}). Then for any constant $\varepsilon>0$,
there exists a constant $C>0$ such that
\begin{equation}\label{gj1}
\|\tilde{w}\|_{W^{2,p}(\Omega)}\leq C\left\{\|\tilde{L}\tilde{w}\|_{L^{p}(\Omega)}+\|B\tilde{w}\|_{W^{1-1/p,p}(\partial\Omega)}\right\}.
\end{equation}
\end{theorem}
\textbf{Proof.}
Since $\bm{\beta}(\bm{x})$ is non-characteristic to $\partial\Omega$, there exists a function $v\in W^{2,p}(\Omega)$ such that $Bv=\varphi$.
Setting $u=\tilde{w}-v$, we obtain a homogeneous problem
\begin{align*}
\tilde{L}u&=c(\bm{x})-\tilde{L}v,\quad  \bm{x}\in\Omega, \\[4pt]
Bu&=0,\quad  \bm{x}\in\partial\Omega,
\end{align*}
instead of (\ref{agl1})-(\ref{agl2}). Thus we just need to prove
\begin{equation}\label{z0}
\|u\|_{W^{2,p}(\Omega)}\leq C\|\tilde{L}u\|_{L^{p}(\Omega)}.
\end{equation}
We prove it by contradiction. If (\ref{z0}) is not true, there must exist a sequence $\{u_{k}\}\in W^{2,p}(\Omega)$ such that
\begin{equation*}
\|u_{k}\|_{L^{p}(\Omega)}=1,\quad \lim_{k\rightarrow\infty}\|\tilde{L}u_{k}\|_{L^{p}(\Omega)}=0,\quad \textrm{and} \ Bu_{k}=0.
\end{equation*}
By using a similar proof in Theorem \ref{32}, we can obtain the estimate
\begin{equation*}
\|u_{k}\|_{W^{2,p}(\Omega)}\leq C\left\{\|u_{k}\|_{L^{p}(\Omega)}+\|\tilde{L}u_{k}\|_{L^{p}(\Omega)}\right\}<\infty.
\end{equation*}
Thus there exists a subsequence, still denoted by $\{u_{k}\}$, is weakly convergent to a function $u\in W^{2,p}(\Omega)$
such that $\|u\|_{L^{p}(\Omega)}=1$.

On the one hand, for each $\zeta\in L^{p/(p-1)}(\Omega)$,
$$\int_{\Omega}\zeta D^{\alpha}u_{k}\textrm{d}\bm{x}\rightarrow\int_{\Omega}\zeta D^{\alpha}u\textrm{d}\bm{x},\quad \textrm{as}\
k\rightarrow\infty,\ |\alpha|\leq2.$$
It leads to $\tilde{L}u=0$ in $\Omega$, after reaching the limit.

On the other hand, the Rellich's theorem implies $\lim_{k\rightarrow\infty}\|u_{k}-u\|_{W^{1,p}(\Omega)}=0$, and thus
\begin{equation*}
0=Bu_{k}=\bm{\beta}\cdot\nabla u_{k}\rightarrow\bm{\beta}\cdot\nabla u=Bu,\quad \textrm{on}\ \partial\Omega.
\end{equation*}
Therefore, we have
\begin{align*}
\tilde{L}u&=0,\quad  \textrm{in} \ \Omega, \\[4pt]
Bu&=0,\quad \textrm{on} \ \partial\Omega.
\end{align*}
The uniqueness result (Corollary 1.23 of Lieberman \cite{lie13}) implies $u\equiv0$ which contradicts $\|u\|_{L^{p}(\Omega)}=1$.
This proves the estimate (\ref{z0}).
\quad\quad$\blacksquare$

\section{Discretization}
This section considers the kernel-based meshfree discretization of Monge-Amp$\grave{\textrm{e}}$re equation (\ref{MA})-(\ref{DBC}) (or (\ref{fp1})-(\ref{fp2})).
We will approximate the solution of Monge-Amp$\grave{\textrm{e}}$re equation by solving the linearized problem (\ref{agl1})-(\ref{agl2}).
Usually, a kernel-based meshfree method involves two important steps: trial and testing.
The purpose of trial is to find a suitable candidate from a finite dimensional approximation space which can approximate the solution function.
Then the testing will evaluate whether this candidate satisfies the equation in the given strategy. We will construct kernel-based trial space by using radial basis functions and implement strongly testing strategy (referred to as meshfree method or collocation method).
\subsection{\textbf{Kernel-based trial space}}
A translation-invariant kernel such as the strictly positive definite radial function $\Phi(\bm{x},\bm{y})=\Phi(\bm{x}-\bm{y})$
will generate a reproducing kernel Hilbert space, the so-called native space $\mathcal{N}_{\Phi}(\Omega)$.
But we will make use of the native space $\mathcal{N}_{\Phi}(\mathbb{R}^{d})$ which is defined in $\mathbb{R}^{d}$ and
described by Fourier transform
\begin{equation*}
\widehat{f}(\boldsymbol{\omega})=(2\pi)^{-d/2}\int_{\mathbb{R}^{d}}f(\bm{x})\textrm{e}^{-i\bm{x}^{T}\boldsymbol{\omega}}\textrm{d}\bm{x}.
\end{equation*}
Native space $\mathcal{N}_{\Phi}(\mathbb{R}^{d})$ consists of all functions $f\in L^{2}(\mathbb{R}^{d})$
with
\begin{equation}\label{nnorm}
\|f\|_{\Phi}^{2}=\int_{\mathbb{R}^{d}}\frac{|\widehat{f}(\boldsymbol{\omega})|^{2}}
{\widehat{\Phi}(\boldsymbol{\omega})}\textrm{d}\boldsymbol{\omega}<\infty.
\end{equation}
Hence, if the Fourier transform of $\Phi:\mathbb{R}^{d}\rightarrow\mathbb{R}$ has the algebraic decay condition
\begin{equation}\label{adc}
c_{1}(1+\|\boldsymbol{\omega}\|_{2}^{2})^{-\sigma}\leq \widehat{\Phi}(\boldsymbol{\omega})\leq c_{2}(1+\|\boldsymbol{\omega}\|_{2}^{2})^{-\sigma}
\end{equation}
for two fixed constants $0<c_{1}<c_{2}$, then the native space $\mathcal{N}_{\Phi}(\mathbb{R}^{d})$ will be norm equivalent to
the Sobolev space $H^{\sigma}(\mathbb{R}^{d})$. Examples of radial functions which satisfy the condition (\ref{adc}) are provided by the families of Whittle-Mat$\acute{\textrm{e}}$rn-Sobolev kernels
\begin{equation}\label{m}
\Phi(\bm{x})=\|\bm{x}\|_{2}^{\sigma-d/2}\mathcal{K}_{\sigma-d/2}(\|\bm{x}\|_{2}),\quad
\mathcal{K}_{\upsilon}\ \textrm{is Bessel functions of the second kind},
\end{equation}
and Wendland's compactly supported radial basis functions. Then,
we can construct the finite dimensional kernel-based trial space generated by this type of $\Phi$.

Let
$Y^{I}=\{\bm{y}_{1},\bm{y}_{2},\ldots,\bm{y}_{N_{I}}\}\subseteq \Omega$ and $Y^{B}=\{\bm{y}_{N_{I}+1},\bm{y}_{N_{I}+2},\ldots,\bm{y}_{N}\}\subseteq \partial\Omega$
be some data sites which are arranged on the domain and its boundary respectively. Then the whole of centers are
$Y=Y^{I}\cup Y^{B}$, which can be used to construct a trial space and determine its degrees of freedom.
We denote $B=B(\bm{0},1)$ as the unit ball in $\mathbb{R}^{d-1}$ defined by using a number of $C^{k,\gamma}-$diffeomorphisms
$\psi_{j}:B\rightarrow V_{j}, \quad 1\leq j \leq K,$
and $V_{j}\subseteq \mathbb{R}^{d}$ are
open sets such that $\partial\Omega=\bigcup_{j=1}^{K}V_{j}$. Some measures are defined as
follows:
$$h_{I}:=\sup_{\bm{y}\in\Omega}\min_{\bm{y}_{j}\in Y^{I}}\|\bm{y}-\bm{y}_{j}\|_{2},\ q_{I}:=\frac{1}{2}\min_{\bm{y}_{i},\bm{y}_{k}\in Y^{I},i\neq k}\|\bm{y}_{i}-\bm{y}_{k}\|_{2},
\quad \textrm{for interior centers} \ Y^{I},$$
$$h_{B}:=\max_{1\leq j\leq K}h_{Bj}=\max_{1\leq j\leq K}\left\{\sup_{\bm{y}\in B=B(\bm{0},1)}
\min_{\bm{y}_{j}\in \psi_{j}^{-1}\left(Y^{B}\bigcap V_{j}\right)}\|\bm{y}-\bm{y}_{j}\|_{2}\right\},
\quad \textrm{for boundary centers} \ Y^{B},$$
$$q_{B}:=\min_{1\leq j\leq K}q_{Bj}=\min_{1\leq j\leq K}\left\{\frac{1}{2}\min_{\bm{y}_{i},\bm{y}_{k}
\in \psi_{j}^{-1}\left(Y^{B}\bigcap V_{j}\right),i\neq k}\|\bm{y}_{i}-\bm{y}_{k}\|_{2}\right\},
\quad \textrm{for boundary centers} \ Y^{B},$$
$$h_{Y}:=\max\{h_{I},h_{B}\}<1,\quad q_{Y}:=\min\{q_{I},q_{B}\}.$$
Using the radial function $\Phi$ and the centers $Y$, then the kernel-based trial space generated by radial basis functions can be represented as
\begin{equation}
\label{ts}
W_{\Phi,Y}=\textrm{span}\{\Phi(\cdot-\bm{y}):\bm{y}\in Y\}.
\end{equation}
\subsection{\textbf{Strongly testing}}
From the trial space $W_{\Phi,Y}$, we can construct an approximate function which has the form
\begin{equation*}
s(\bm{x})=\sum_{j=1}^{N}c_{j}\Phi(\bm{x}-\bm{y}_{j}),\quad \bm{y}_{j}\in Y,\ \textrm{and}\ \forall \bm{x}\in \Omega\subseteq\mathbb{R}^{d}.
\end{equation*}
We expect $s(\bm{x})$ to approximate the solution of the equation (\ref{agl1})-(\ref{agl2}) in the following way
\begin{align}
\bm{A}(\bm{x}):D^{2}s(\bm{x})+\bm{b}(\bm{x})
\cdot\nabla s(\bm{x})-\varepsilon s(\bm{x})&=c(\bm{x}),\quad \textrm{for}\ \bm{x}\in\Omega,
\label{llp1} \\[4pt]
\bm{\beta}(\bm{x})\cdot\nabla s(\bm{x})&=\varphi(\bm{x}),\quad \textrm{for}\ \bm{x}\in\partial\Omega.
\label{llp2}
\end{align}
Then the numerical solution can be updated by $u(\bm{x})\leftarrow v(\bm{x})+s(\bm{x})$.

However, the equation (\ref{llp1})-(\ref{llp2}) is still a continuum problem over the domain $\Omega$ and
cannot be directly solved computationally. We introduce a strongly testing of this
problem based on a set of collocation points $X=X^{I}\cup X^{B}$ with
$X^{I}=\{\bm{x}_{1},\bm{x}_{2},\ldots,\bm{x}_{M_{I}}\}\subseteq \Omega$ and $X^{B}=\{\bm{x}_{M_{I}+1},\bm{x}_{M_{I}+2},\ldots,\bm{x}_{M}\}\subseteq \partial\Omega$.
Denote the fill distance of the data sites $X^{I}$ and $X^{B}$ as
$$s_{I}:=\sup_{\bm{x}\in\Omega}\min_{\bm{x}_{j}\in X^{I}}\|\bm{x}-\bm{x}_{j}\|_{2},$$
$$s_{B}:=\max_{1\leq j\leq K}s_{Bj}=\max_{1\leq j\leq K}\left\{\sup_{\bm{x}\in B=B(\bm{0},1)}
\min_{\bm{x}_{j}\in \psi_{j}^{-1}\left(X^{B}\bigcap V_{j}\right)}\|\bm{x}-\bm{x}_{j}\|_{2}\right\}$$
respectively. Thus the discretized problem of the equation (\ref{llp1})-(\ref{llp2}) can be given by
\begin{align}
\bm{A}(\bm{x}_{i}):D^{2}s(\bm{x}_{i})+\bm{b}(\bm{x}_{i})
\cdot\nabla s(\bm{x}_{i})-\varepsilon s(\bm{x}_{i})&=c(\bm{x}_{i}),\quad\bm{x}_{i}\in X^{I},
\label{lisan1} \\[4pt]
\bm{\beta}(\bm{x}_{i})\cdot\nabla s(\bm{x}_{i})&=\varphi(\bm{x}_{i}),\quad \bm{x}_{i}\in X^{B}.
\label{lisan2}
\end{align}

\begin{remark}
(1) We are using two sets of scattered point sets $Y$ (centers: scattered data which is used to construct trial space) and $X$ (collocation points: scattered data which is used to test). In fact, this method is commonly referred to as Kansa's method \cite{kansa86,kansa90a,kansa90b} when $X=Y$. However, the numerical experiments of Hon et al. \cite{hon} showed that Kansa's method cannot be well-posed for arbitrary centers locations. So, a enough oversampling is necessary when using kernel-based meshfree method to solve partial differential equations.
This naturally requires the numbers of data to meet $M>N$. As a result, the systems (\ref{lisan1})-(\ref{lisan2}) becomes a least squares problem.

(2) With the help of the Newton-Raphson linearized method, the original difficult task of
solving the fully nonlinear Monge-Amp$\grave{\textrm{e}}$re equation (\ref{MA})-(\ref{DBC}) (or (\ref{fp1})-(\ref{fp2})), which has multiple solutions (i.e., any two solutions differ by a constant),
is now reduced to a feasible task of solving a
send-order linear problem (\ref{lisan1})-(\ref{lisan2}). This prompts us to use
kernel-based meshfree method to solve the original nonlinear problem via its linearized problem.

(3) According to the expansion formulas (\ref{ffp1})-(\ref{ffp2}), we hope $v(\bm{x})$ is a function in the neighborhood of the solution $u(\bm{x})$, specifically, $v(\bm{x})$ should be in a ball around $u(\bm{x})$ with radius $R>0$ measured with respect to $\|\cdot\|_{H^{\sigma}(\Omega)}$. During the practical computational process, we can obtain it by computing a numerical solution $s_{1}$ of (\ref{lisan1})-(\ref{lisan2}) with initial guess $v=u_{0}$ firstly and then updating $v:=u_{k}\leftarrow u_{k-1}+s_{k}$ through solving (\ref{lisan1})-(\ref{lisan2}) via iteration.
This technique has been used in Loeper et al. \cite{loep} and Kawecki et al. \cite{kaw}.
In addition, according to Loeper et al. \cite{loep} we know that the Newton-Raphson method (the linearized equation (\ref{gl1})-(\ref{gl2}) in this paper) can produce an ideal approximation to the solution of nonlinear problem (\ref{ffp1})-(\ref{ffp2}) when setting $v\leftarrow u_{k-1}$ and implementing cyclic iteration.
\end{remark}
\section{Stability analysis}
Let $\Pi_{X^{I}}$ and $\Pi_{X^{B}}$ be
the function evaluation operators at the data sites $X^{I}$ and $X^{B}$ respectively,
then the linear systems (\ref{lisan1})-(\ref{lisan2}) can also be rewritten as
\begin{align}
\Pi_{X^{I}}\tilde{L}s& = \Pi_{X^{I}}c = \Pi_{X^{I}}\tilde{L}\tilde{w},
\label{51} \\[4pt]
\Pi_{X^{B}}Bs & = \Pi_{X^{B}}\varphi =\Pi_{X^{B}}B\tilde{w}.
\label{52}
\end{align}
We do not attempt to solve the linear systems (\ref{51})-(\ref{52}) exactly, because it will be overdetermined.
Thus, we only require that one of the algebraic solvers is clever enough to produce a $s\in W_{\Phi,Y}$ under the given tolerance
\begin{equation}\label{tolerance}
\max\left\{\|\Pi_{X^{I}}\tilde{L}(\tilde{w}-s)\|_{\infty,X^{I}},\|\Pi_{X^{B}}B(\tilde{w}-s)\|_{\infty,X^{B}}\right\}\leq \emph{tol}.
\end{equation}
This can be done for example by residual minimization
\begin{equation*}\label{residual}
s=\arg\min\left\{\|\Pi_{X^{I}}\tilde{L}(\tilde{w}-s)\|_{\infty,X^{I}},\|\Pi_{X^{B}}B(\tilde{w}-s)\|_{\infty,X^{B}}:
s\in  W_{\Phi,Y}\right\}.
\end{equation*}
In addition, in order to obtain the stability of our discrete scheme (\ref{lisan1})-(\ref{lisan2}) or (\ref{51})-(\ref{52}),
it is necessary to introduce a map $I_{h}: \tilde{w}\rightarrow I_{h}\tilde{w}\in W_{\Phi,Y}$ via interpolation
\begin{equation}\label{interpolation}
I_{h}\tilde{w}(\bm{y}_{k})=\sum_{j=1}^{N}c_{j}\Phi(\bm{y}_{k}-\bm{y}_{j})=u(\bm{y}_{k}),\quad \bm{y}_{k}\in Y, k=1,2,\ldots,N,
\end{equation}
for the unknown coefficients $c_{1},c_{2},\ldots,c_{N}$ are determined by solving the above linear systems.
Obviously, $I_{h}\tilde{w}-s\in W_{\Phi,Y}$. It can be bounded as in the following theorem.
\begin{theorem}\label{coerciveness}
Let $\Omega\subseteq \mathbb{R}^{d}$ be a uniformly convex domain which has a $C^{k,s}-$boundary with $s\in[0,1)$.
Let $\sigma=k+s$, $k=\lfloor\sigma\rfloor> d/2+3$.
Let $\bm{A}(\bm{x})$ be a symmetric uniformly positive definite matrix-valued function satisfying (\ref{ell}).
Suppose that the coefficients of the equation (\ref{agl1})-(\ref{agl2}) are smooth such that the solution $\tilde{w}\in H^{\sigma}(\Omega)$.
 Let a kernel $\Phi$ satisfy the algebraic decay condition (\ref{adc}) with the smoothness $\sigma$. Let $Y$ be
quasi-uniform in the sense that $h_{Y}\leq cq_{Y}$. Let the testing data sites $X$ also be quasi-uniform.
Denote the interpolant of $\tilde{w}$
on $Y$ by $I_{h}\tilde{w}$. Let $s\in W_{\Phi,Y}$ be the collocation solution that satisfies
(\ref{51})-(\ref{52}). Let $s_{I}$ and $s_{B}$ be the fill distance of the data sites $X^{I}$ and $X^{B}$
respectively, and $s_{X}=\max\{s_{I},s_{B}\}$. If the testing discretizations is finer than the trial discretization and
satisfies condition
\begin{equation}\label{condition}
Cs_{X}^{\sigma-2}h_{Y}^{-\sigma}<\frac{1}{2},
\end{equation}
then there exists a constant $C>0$ such that
\begin{equation}\label{462}
\|I_{h}\tilde{w}-s\|^{2}_{L^{2}(\Omega)}\leq C
 \left\{\|\Pi_{X^{I}}\tilde{L}(I_{h}\tilde{w}-s)\|^{2}_{\infty,X^{I}}+s_{B}^{-1}
\|\Pi_{X^{B}}B(I_{h}\tilde{w}-s)\|^{2}_{\infty,X^{B}}\right\}.
\end{equation}
\end{theorem}
\textbf{Proof.}
First, $I_{h}\tilde{w}-s\in H^{\sigma}(\Omega)$ satisfies the equations (\ref{agl1})-(\ref{agl2})
with $c=\tilde{L}(I_{h}\tilde{w}-s)$ and $\varphi=B(I_{h}\tilde{w}-s)$.
Hence, with the help of Theorem \ref{33} we have
\begin{equation}\label{gcc}
\|I_{h}\tilde{w}-s\|_{L^{2}(\Omega)}\leq C\left\{\|\tilde{L}(I_{h}\tilde{w}-s)\|_{L^{2}(\Omega)}+\|B(I_{h}\tilde{w}-s)\|_{H^{1/2}(\partial\Omega)}\right\}.
\end{equation}
So we need to bound the two terms on the right-hand side separately.

Using the well-known sampling inequality (for example, Theorem 3.2 of Arcangeli et al. \cite{arc}) and the inverse inequality (Lemma 2.1 of Liu et al. \cite{liu25}), we have
\begin{align*}
\|\tilde{L}(I_{h}\tilde{w}-s)\|_{L^{2}(\Omega)}&\leq C\left\{s_{I}^{\sigma-2}\|\tilde{L}(I_{h}\tilde{w}-s)\|_{H^{\sigma-2}(\Omega)}
+\|\Pi_{X^{I}}\tilde{L}(I_{h}\tilde{w}-s)\|_{\infty,X^{I}}\right\}
\\[4pt]
&\leq Cs_{I}^{\sigma-2}\|I_{h}\tilde{w}-s\|_{H^{\sigma}(\Omega)}
+C\|\Pi_{X^{I}}\tilde{L}(I_{h}\tilde{w}-s)\|_{\infty,X^{I}}
\\[4pt]
&\leq Cs_{I}^{\sigma-2}h_{Y}^{-\sigma}\|I_{h}\tilde{w}-s\|_{L^{2}(\Omega)}
+C\|\Pi_{X^{I}}\tilde{L}(I_{h}\tilde{w}-s)\|_{\infty,X^{I}}
\\[4pt]
&\leq Cs_{X}^{\sigma-2}h_{Y}^{-\sigma}\|I_{h}\tilde{w}-s\|_{L^{2}(\Omega)}
+C\|\Pi_{X^{I}}\tilde{L}(I_{h}\tilde{w}-s)\|_{\infty,X^{I}}.
\end{align*}

For the boundary term, we use the definition of the Sobolev norm on the boundary $\partial\Omega$, the sampling
inequality, the trace theorem (Theorem 8.7 of Wloka \cite{wlo}), and the inverse inequality. If we denote
$w_{j}=(B(I_{h}\tilde{w}-s)\omega_{j})\circ\psi_{j}\in H^{\sigma-1/2}(B)$, then
\begin{align*}
&\|B(I_{h}\tilde{w}-s)\|^{2}_{H^{1/2}(\partial\Omega)}=\sum_{j=1}^{K}\|w_{j}\|^{2}_{H^{1/2}(B)}
\\[4pt]
&\leq C\sum_{j=1}^{K}\left(s_{Bj}^{\sigma-2}\|w_{j}\|_{H^{\sigma-3/2}(B)}+
s_{Bj}^{-1/2}\|\Pi_{\psi_{j}^{-1}\left(X^{B}\bigcap V_{j}\right)} w_{j}\|_{\infty,\psi_{j}^{-1}\left(X^{B}\bigcap V_{j}\right)}
\right)^{2}
\\[4pt]
&\leq C\sum_{j=1}^{K}\left(s_{Bj}^{2\sigma-4}\|w_{j}\|^{2}_{H^{\sigma-3/2}(B)}+
s_{Bj}^{-1}\|\Pi_{\psi_{j}^{-1}\left(X^{B}\bigcap V_{j}\right)} w_{j}\|^{2}_{\infty,\psi_{j}^{-1}\left(X^{B}\bigcap V_{j}\right)}
\right)
\\[4pt]
&\leq Cs_{B}^{2\sigma-4}\|B(I_{h}\tilde{w}-s)\|^{2}_{H^{\sigma-3/2}(\partial\Omega)}+Cs_{B}^{-1}
\|\Pi_{X^{B}}B(I_{h}\tilde{w}-s)\|^{2}_{\infty,X^{B}}
\\[4pt]
&\leq Cs_{B}^{2\sigma-4}\|I_{h}\tilde{w}-s\|^{2}_{H^{\sigma-1/2}(\partial\Omega)}+Cs_{B}^{-1}
\|\Pi_{X^{B}}B(I_{h}\tilde{w}-s)\|^{2}_{\infty,X^{B}}
\\[4pt]
&\leq Cs_{B}^{2\sigma-4}\|I_{h}\tilde{w}-s\|^{2}_{H^{\sigma}(\Omega)}+Cs_{B}^{-1}
\|\Pi_{X^{B}}B(I_{h}\tilde{w}-s)\|^{2}_{\infty,X^{B}}
\\[4pt]
&\leq Cs_{B}^{2\sigma-4}h_{Y}^{-2\sigma}\|I_{h}\tilde{w}-s\|^{2}_{L^{2}(\Omega)}+Cs_{B}^{-1}
\|\Pi_{X^{B}}B(I_{h}\tilde{w}-s)\|^{2}_{\infty,X^{B}}
\\[4pt]
&\leq Cs_{X}^{2\sigma-4}h_{Y}^{-2\sigma}\|I_{h}\tilde{w}-s\|^{2}_{L^{2}(\Omega)}+Cs_{B}^{-1}
\|\Pi_{X^{B}}B(I_{h}\tilde{w}-s)\|^{2}_{\infty,X^{B}}.
\end{align*}
Finally, combing the above inequalities with (\ref{gcc}) yields the result.\quad\quad $\blacksquare$

Immediately, we can bound $\|\Pi_{X^{I}}\tilde{L}(I_{h}\tilde{w}-s)\|^{2}_{\infty,X^{I}}+s_{B}^{-1}
\|\Pi_{X^{B}}B(I_{h}\tilde{w}-s)\|^{2}_{\infty,X^{B}}$.
\begin{theorem}\label{bound}
Under the same assumption as in Theorem \ref{coerciveness}, there exists a constant $C>0$ such that
\begin{equation*}
\|\Pi_{X^{I}}\tilde{L}(I_{h}\tilde{w}-s)\|^{2}_{\infty,X^{I}}+s_{B}^{-1}
\|\Pi_{X^{B}}B(I_{h}\tilde{w}-s)\|^{2}_{\infty,X^{B}}\leq
Ch_{Y}^{2(\sigma-3-d/2)}\|\tilde{w}\|^{2}_{H^{\sigma}(\Omega)}+C\cdot s_{B}^{-1}tol^{2}.
\end{equation*}
\end{theorem}
\textbf{Proof.}
To bound the first term, putting the exact solution $\tilde{w}$ into the norm yields
\begin{align*}
\|\Pi_{X^{I}}\tilde{L}(I_{h}\tilde{w}-s)\|^{2}_{\infty,X^{I}}&\leq
C\|\Pi_{X^{I}}\tilde{L}(I_{h}\tilde{w}-\tilde{w})\|^{2}_{\infty,X^{I}}+C\cdot tol^{2}
\\[4pt]
&=C\|\tilde{L}(I_{h}\tilde{w}-\tilde{w})\|^{2}_{\infty,X^{I}}+C\cdot tol^{2}
\\[4pt]
&\leq C\|\tilde{L}(I_{h}\tilde{w}-\tilde{w})\|^{2}_{\infty,\Omega}+C\cdot tol^{2}
\\[4pt]
&\leq C\|I_{h}\tilde{w}-\tilde{w}\|^{2}_{W^{2,\infty}(\Omega)}+C\cdot tol^{2}\\[4pt]
&\leq Ch_{I}^{2(\sigma-2-d/2)}\|I_{h}\tilde{w}-\tilde{w}\|^{2}_{H^{\sigma}(\Omega)}+C\cdot tol^{2}\\[4pt]
&\leq Ch_{Y}^{2(\sigma-2-d/2)}\|\tilde{w}\|^{2}_{H^{\sigma}(\Omega)}+C\cdot tol^{2}.
\end{align*}
Where in the fourth inequality, we used sampling inequality an the fact that $I_{h}\tilde{w}-\tilde{w}$ is vanishing on $Y^{I}$.

We denote $w_{j}=(B(I_{h}\tilde{w}-\tilde{w})\omega_{j})\circ\psi_{j}\in H^{\sigma-1/2}(B)$
and $v_{j}=((I_{h}\tilde{w}-\tilde{w})\omega_{j})\circ\psi_{j}$. To bound the second term, using the trace theorem,
the quasi-uniform property of $Y$, and the same  final step as the above proof, we can deduce
\begin{align*}
\|\Pi_{X^{B}}B(I_{h}\tilde{w}-s)\|^{2}_{\infty,X^{B}}
&\leq C\|\Pi_{X^{B}}B(I_{h}\tilde{w}-\tilde{w})\|^{2}_{\infty,X^{B}}+C\cdot tol^{2}\\[4pt]
&= C\|B(I_{h}\tilde{w}-\tilde{w})\|^{2}_{\infty,X^{B}}+C\cdot tol^{2}\\[4pt]
&\leq C\max_{1\leq j\leq K}\|w_{j}\|^{2}_{L^{\infty}(B)}+C\cdot tol^{2}
\\[4pt]
&\leq C\max_{1\leq j\leq K}\|v_{j}\|^{2}_{W^{1,\infty}(B)}+C\cdot tol^{2}
\\[4pt]
&\leq C\max_{1\leq j\leq K}h_{Bj}^{2(\sigma-3/2-d/2)}\|v_{j}\|^{2}_{H^{\sigma-1/2}(B)}+C\cdot tol^{2}
\\[4pt]
&\leq Ch_{B}^{2(\sigma-3/2-d/2)}\sum_{j=1}^{K}\|v_{j}\|^{2}_{H^{\sigma-1/2}(B)}+C\cdot tol^{2}\\[4pt]
&=Ch_{B}^{2(\sigma-3/2-d/2)}\|I_{h}\tilde{w}-\tilde{w}\|^{2}_{H^{\sigma-1/2}(\partial\Omega)}+C\cdot tol^{2}\\[4pt]
&\leq Ch_{B}^{2(\sigma-3/2-d/2)}\|I_{h}\tilde{w}-\tilde{w}\|^{2}_{H^{\sigma}(\Omega)}+C\cdot tol^{2}\\[4pt]
&\leq Ch_{Y}^{2(\sigma-3/2-d/2)}\|\tilde{w}\|^{2}_{H^{\sigma}(\Omega)}+C\cdot tol^{2}.
\end{align*}
In addition, according to the quasi-uniform property of $X$ and the condition (\ref{condition}) we have the fact
$$s_{B}^{-1}h_{Y}^{2(\sigma-3/2-d/2)}\leq Ch_{Y}^{-\sigma/(\sigma-2)}h_{Y}^{2(\sigma-3/2-d/2)}\leq
Ch_{Y}^{2(\sigma-3-d/2)}.$$
Thus, combining all of above results completes the proof.
\quad\quad $\blacksquare$

\section{Convergence}
We now prove $L^{2}$ error between the solution $w(\bm{x})$ of (\ref{gl1})-(\ref{gl2}) and the numerical solution $s(\bm{x})$ of (\ref{lisan1})-(\ref{lisan2}), which also characterizes the error between the exact solution $u(\bm{x})$ and its approximation.
We can easily obtain the following approximation results first.
\begin{theorem}
Let the assumptions of Theorem \ref{32} be fulfilled. Let $w\in H^{2}(\Omega)$ be the solution of (\ref{gl1})-(\ref{gl2}) and $\tilde{w}\in H^{2}(\Omega)$ be the unique solution of (\ref{agl1})-(\ref{agl2}). Then for any constant $\varepsilon>0$,
there exists a constant $C>0$ such that
\begin{equation}\label{gj2}
\inf_{c\in\mathbb{R}}\|\tilde{w}-w+c\|_{L^{2}(\Omega)}\leq C\varepsilon\|w\|_{L^{2}(\Omega)}.
\end{equation}
\end{theorem}
\textbf{Proof.}
By subtracting the equation (\ref{gl1})-(\ref{gl2}) from the equation (\ref{agl1})-(\ref{agl2}), we obtain
\begin{align*}
\bm{A}(\bm{x}):D^{2}\left(\tilde{w}(\bm{x})-w(\bm{x})\right)+\bm{b}(\bm{x})
\cdot\nabla \left(\tilde{w}(\bm{x})-w(\bm{x})\right)-\varepsilon\left(\tilde{w}(\bm{x})-w(\bm{x})\right)&=\varepsilon w(\bm{x}),\quad \textrm{for}\ \bm{x}\in\Omega,
\\[4pt]
\bm{\beta}(\bm{x})\cdot\nabla \left(\tilde{w}(\bm{x})-w(\bm{x})\right)&=0,\quad\quad\quad \textrm{for}\ \bm{x}\in\partial\Omega.
\end{align*}
This equation has unique solution $\tilde{w}(\bm{x})-w(\bm{x})$, and according to Theorem \ref{33} we have
\begin{equation*}
\|\tilde{w}-w\|_{H^{2}(\Omega)}\leq C\varepsilon\|w\|_{L^{2}(\Omega)}.
\end{equation*}
This proves the estimate (\ref{gj2}). \quad\quad$\blacksquare$

Thus, the remaining work is to prove $L^{2}$ error between the solution $\tilde{w}(\bm{x})$ of (\ref{agl1})-(\ref{agl2}) and $s(\bm{x})$.
\begin{theorem}\label{mmm}
Let $\Omega\subseteq \mathbb{R}^{d}$ be a uniformly convex domain which has a $C^{k,s}-$boundary with $s\in[0,1)$.
Let $\sigma=k+s$, $k=\lfloor\sigma\rfloor> d/2+3$.
Let $\bm{A}(\bm{x})$ be a symmetric uniformly positive definite matrix-valued function satisfying (\ref{ell}).
Let $w$ and $\tilde{w}$ be the solutions of (\ref{gl1})-(\ref{gl2}) and (\ref{agl1})-(\ref{agl2}), respectively.
Suppose that the coefficients of the equation (\ref{agl1})-(\ref{agl2}) are smooth such that the solution $\tilde{w}\in H^{\sigma}(\Omega)$.
 Let a kernel $\Phi$ satisfy the algebraic decay condition (\ref{adc}) with the smoothness $\sigma$. Let $Y$ be
quasi-uniform in the sense that $h_{Y}\leq cq_{Y}$. Let the testing data sites $X$ also be quasi-uniform.
Denote the interpolant of $\tilde{w}$
on $Y$ by $I_{h}\tilde{w}$. Let $s_{I}$ and $s_{B}$ be the fill distance of the data sites $X^{I}$ and $X^{B}$
respectively, and $s_{X}=\max\{s_{I},s_{B}\}$. Suppose $s\in W_{\Phi,Y}$ is the
collocation solution of (\ref{51})-(\ref{52}) obtained by choosing
\begin{equation}\label{tolerance22}
tol=s^{1/2}_{B}h_{Y}^{\sigma-3-d/2}.
\end{equation}
If the testing discretizations is finer than the trial discretization and
satisfies condition (\ref{condition}), then there exists a constant $C>0$ such that
\begin{equation*}
\|\tilde{w}-s\|_{L^{2}(\Omega)}\leq
Ch^{\sigma-3-d/2}_{Y}\|\tilde{w}\|_{H^{\sigma}(\Omega)}.
\end{equation*}
Further, the error between $w$ and $s$ can be bound by
\begin{equation*}
\inf_{c\in\mathbb{R}}\|w-s+c\|_{L^{2}(\Omega)}\leq
\max\left\{\frac{C\varepsilon}{1-C\varepsilon},\ Ch_{Y}^{\sigma-3-d/2}\right\}\|\tilde{w}\|_{H^{\sigma}(\Omega)}.
\end{equation*}
with any $\varepsilon>0$ and a constant $C>0$.
\end{theorem}
\textbf{Proof.}
The $L^{2}$ error between the solution $\tilde{w}$ and its approximation $s$ can be split into
\begin{align*}
\|\tilde{w}-s\|_{L^{2}(\Omega)}&\leq \|\tilde{w}-I_{h}\tilde{w}\|_{L^{2}(\Omega)}+\|I_{h}\tilde{w}-s\|_{L^{2}(\Omega)}.
\end{align*}
The first term on the right-hand side is the radial basis functions interpolation error, which can be easily obtained by using Lemma 5.1 of Liu et al. \cite{liu23}.
For the second term, using Theorem \ref{coerciveness} and \ref{bound} we have
\begin{align*}
\|\tilde{w}-s\|_{L^{2}(\Omega)}&\leq
\|\tilde{w}-I_{h}\tilde{w}\|_{L^{2}(\Omega)}+\|I_{h}\tilde{w}-s\|_{L^{2}(\Omega)}
\\[4pt]
&\leq Ch_{Y}^{\sigma}\|\tilde{w}\|_{H^{\sigma}(\Omega)}+Ch_{Y}^{\sigma-3-d/2}\|\tilde{w}\|_{H^{\sigma}(\Omega)}+C\cdot s_{B}^{-1/2}tol.
\\[4pt]
&\leq Ch^{\sigma-3-d/2}_{Y}\|\tilde{w}\|_{H^{\sigma}(\Omega)}.
\end{align*}
In addition, according to Theorem \ref{gj2} we have
\begin{align*}
\inf_{c\in\mathbb{R}}\|w-s+c\|_{L^{2}(\Omega)}&\leq
\inf_{c\in\mathbb{R}}\|w-\tilde{w}+c\|_{L^{2}(\Omega)}+\|\tilde{w}-s\|_{L^{2}(\Omega)}
\\[4pt]
&\leq \frac{C\varepsilon}{1-C\varepsilon}\|\tilde{w}\|_{H^{\sigma}(\Omega)}+Ch_{Y}^{\sigma-3-d/2}\|\tilde{w}\|_{H^{\sigma}(\Omega)}
\\[4pt]
&\leq \max\left\{\frac{C\varepsilon}{1-C\varepsilon},\ Ch_{Y}^{\sigma-3-d/2}\right\}\|\tilde{w}\|_{H^{\sigma}(\Omega)}.
\end{align*}
This completes the proof.\quad\quad$\blacksquare$

\section{Numerical experiments}
In this section, we provide several numerical examples and deal with numerical efficiency.
We consider the kernel-based meshfree method (\ref{lisan1})-(\ref{lisan2}) for solving the Monge-Amp$\grave{\textrm{e}}$re equation (\ref{MA}) with optimal transport boundary condition (\ref{DBC}).
In the experiments, we use Whittle-Mat$\acute{\textrm{e}}$rn-Sobolev kernel
\begin{align*}
Cubic~Mat\acute{e}rn~RBF&: \quad (15+15\delta r+6(\delta r)^{2}+(\delta r)^{3})\textrm{e}^{-\delta r},
\quad\quad \sigma=\frac{d+7}{2} \ \textrm{smoothness}
\end{align*}
to construct trial spaces. We set $d=2$, $\delta=2.0$, and fix the penalty constant of the equation (\ref{lisan1}) as $\varepsilon=10^{-6}$.
The initial iteration is given by
$u_{0}=\frac{1}{2}(x^{2}+y^{2})$. And the iteration stop criterion is set as $|s_{k}|_{H^{1}(\Omega)}<10^{-6}$.
Simple calculation shows that the theoretical convergence order of meshfree collocation method is about $\sigma-3-d/2=0.5$ when $d=2$.
We choose $N_{I}=100,200,400,800,1600,3200$ interior center point sets to be from Halton points, and respectively $N_{B}=\lfloor4(\sqrt N_{I}-1)\rfloor$ points uniformly on the boundary.
To ensure testing stability, the collocation is implemented on the next fine point sets.
In our experiments, the discrete linear system is solved by least square method with \textit{tol} defined by (\ref{tolerance22}) coupled with the condition (\ref{condition}). Computations were performed on a laptop with 1.3 GHz Intel Core i7-1065G7 processor, using MATLAB running in the Windows 10 operating system.

\subsection{Example 1: unit disk to unit disk}
In the first example, we consider a transport problem from unit disk to unit disk in $\mathbb{R}^{2}$. The source domain $\Omega$ and the target domain $\Omega^{*}$ are given by
$$\Omega=\{(x,y):x^{2}+y^{2}<1\},\quad \Omega^{*}=\{(x,y):x^{2}+y^{2}<1\},$$
which leads to a boundary condition
$$b(\nabla u):=|\nabla u|^{2}-1=0,\quad \textrm{on}\ \partial\Omega.$$
The mass density $f$ is chosen so that the true solution and $g$ are given by
$$u(x,y)=\frac{1}{2}(x^{2}+y^{2})-\frac{1}{4},\quad g(\nabla u)=(1+|\nabla u|^{2})^{-2}.$$

\begin{figure}[H]
\begin{minipage}[t]{0.5\textwidth}
\centering
\includegraphics[width=3 in]{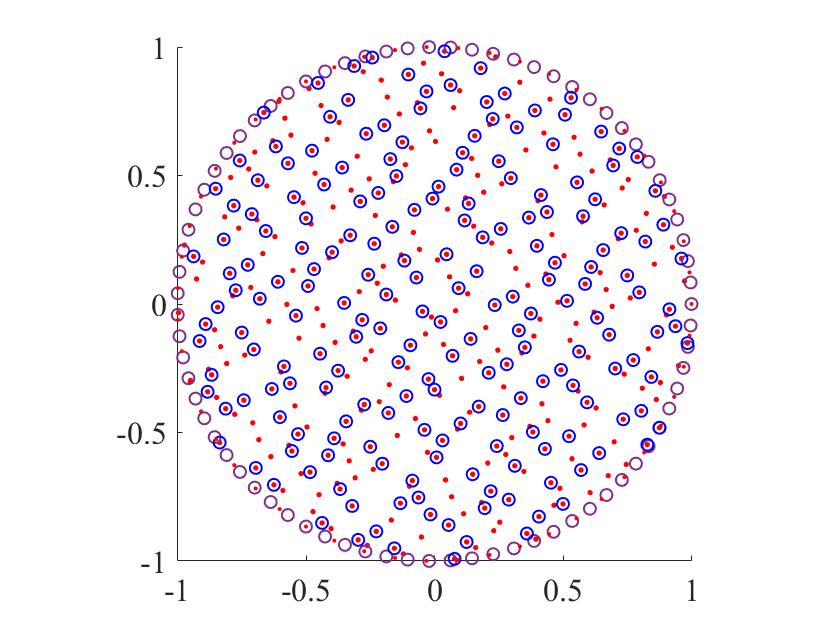}
\end{minipage}%
\begin{minipage}[t]{0.5\textwidth}
\centering
\includegraphics[width=3 in]{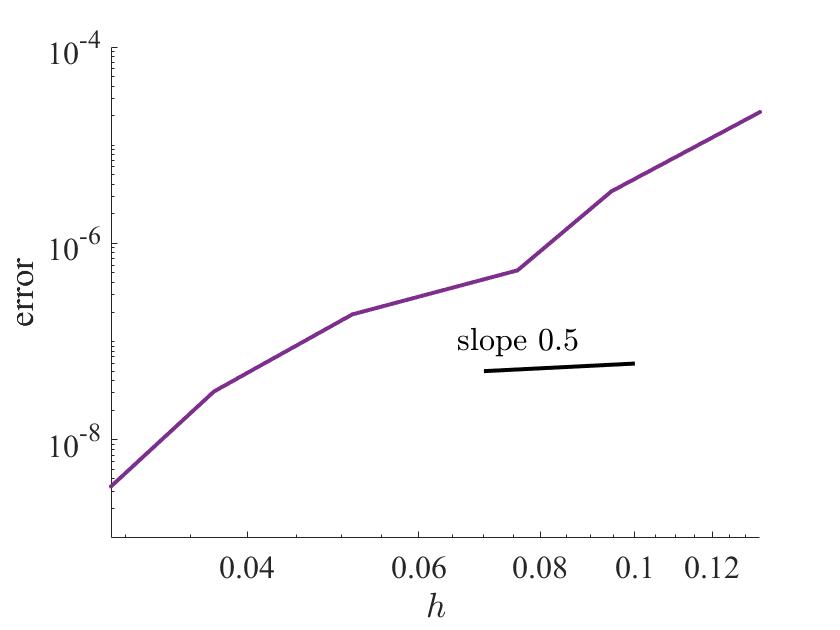}
\end{minipage}%
\caption{The collocation points distribution (left) and $L^{2}$ error (right) of example 1.} \label{f2}
\end{figure}

Fig.\ref{f2} (left) shows a distribution of Halton collocation points and the centers
in the source domain $\Omega$. Fig.\ref{f2} (right) shows the change of the $L^{2}$-error
$$\|u-s\|_{L^{2}(\Omega)}:=\inf_{c\in\mathbb{R}}\|u-s+c\|_{L^{2}(\Omega)}$$
between the true solution $u$ and numerical solution $s$ (as the meshsize $h$ decreases) and the convergence order proved by the theoretical analysis in this paper. From Fig.\ref{f2}, it can be observed that $L^{2}$-error decreases with the increasing points (or decreasing $h$) and
the proposed kernel-based meshfree method is highly
effective.
But it can be seen that the descent
curve of $L^{2}$-error is faster than our theoretical slope. This indicates that our theoretical result is not yet optimal, and a further refined proof will still be needed in the future. The detailed approximation error of $u_{x},u_{y},u$ obtained by kernel-based meshfree method are listed in Table \ref{table1}.
\begin{table}[H]
\setlength{\abovecaptionskip}{8pt}
\setlength{\belowcaptionskip}{0pt}
\setlength{\tabcolsep}{2mm}
\centering
\renewcommand\arraystretch{1.2}
\caption{$L^{2}$-error for different $N_{I}$ (example 1).}
\setlength{\tabcolsep}{3.5mm}{\begin{tabular}{ccccccccccc}
\hline
$N_{I}=\sharp(Y^{I})$&$\|u_x-s_{x}\|_{L^{2}(\Omega)}$&$\|u_y-s_{y}\|_{L^{2}(\Omega)}$&$\|u-s\|_{L^{2}(\Omega)}$\\
\hline
100&9.273279e-05&7.417399e-05&2.175515e-05\\
200&1.896768e-05&1.777116e-05&3.386882e-06\\
400&3.705999e-06&3.806440e-06&5.319821e-07\\
800&1.051517e-06&1.008836e-06&1.893471e-07\\
1600&2.348066e-07&2.364035e-07&3.110477e-08\\
3200&5.263821e-08&5.176824e-08&3.350755e-09\\
\hline
\end{tabular}}\\ \label{table1}
\end{table}

\subsection{Example 2: unit disk to ellipse}
Next we consider the problem of mapping a unit disk to the ellipse in $\mathbb{R}^{2}$.
The source domain $\Omega$ and the target domain $\Omega^{*}$ are given by
$$\Omega=\{(x,y):x^{2}+y^{2}<1\},\quad \Omega^{*}=\{(x,y):\frac{1}{4}x^{2}+\frac{1}{9}y^{2}<1\},$$
which leads to a boundary condition
$$b(\nabla u):=\frac{1}{4}u_{x}^{2}+\frac{1}{9}u_{y}^{2}-1=0,\quad \textrm{on}\ \partial\Omega.$$
The mass density $f$ is chosen so that the true solution and $g$ are given by
$$u(x,y)=\frac{2}{3}(2\sqrt{2}-1)-\sqrt{2-x^{2}-y^{2}},\quad g(\nabla u)=(1+|\nabla u|^{2})^{-2}.$$

\begin{figure}[H]
\centering
\includegraphics[width=3 in]{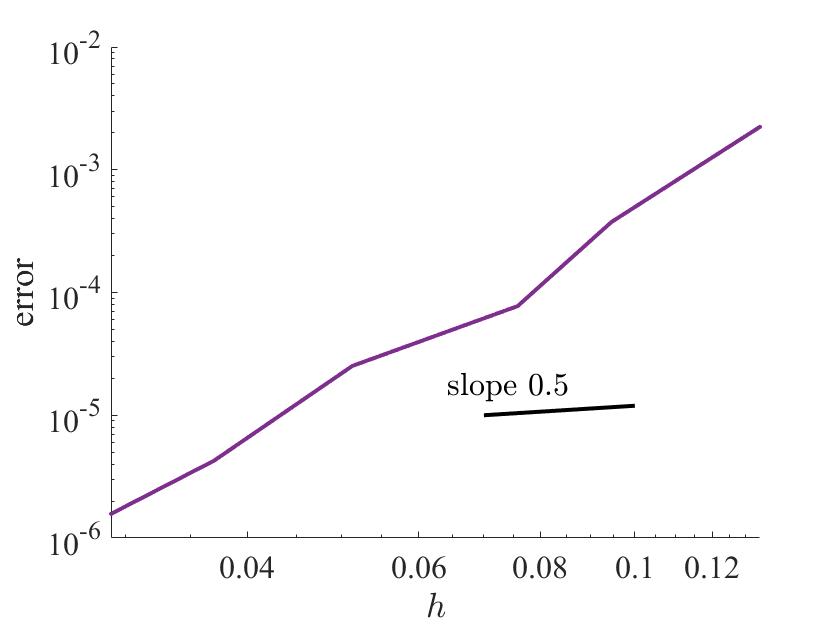}
\caption{$L^{2}$ error as the function of $h$ (example 2).} \label{f3}
\end{figure}

In the experiment, the selection of collocation points in the source domain remains the same as in the previous example (see Fig.\ref{f2} (left)).
Fig.\ref{f3} shows the change of the $L^{2}$-error
between the true solution $u$ and numerical solution $s$ and the convergence order proved by the theoretical analysis in this paper.
From Fig.\ref{f3}, we can observe that our meshfree
collocation method is sill highly effective even for this challenging example (the true solution has an unbounded gradient). However, we can still observe that the descent
curve of $L^{2}$-error is faster than our theoretical slope. This indicates that our theory needs further optimization once again. The detailed approximation error of $u_{x},u_{y},u$ obtained by kernel-based meshfree method are listed in Table \ref{table2}.
\begin{table}[H]
\setlength{\abovecaptionskip}{8pt}
\setlength{\belowcaptionskip}{0pt}
\setlength{\tabcolsep}{2mm}
\centering
\renewcommand\arraystretch{1.2}
\caption{$L^{2}$-error for different $N_{I}$ (example 2).}
\setlength{\tabcolsep}{3.5mm}{\begin{tabular}{ccccccccccc}
\hline
$N_{I}=\sharp(Y^{I})$&$\|u_x-s_{x}\|_{L^{2}(\Omega)}$&$\|u_y-s_{y}\|_{L^{2}(\Omega)}$&$\|u-s\|_{L^{2}(\Omega)}$\\
\hline
100&7.103073e-03&1.187480e-02&2.237054e-03\\
200&1.355616e-03&2.255051e-03&3.747426e-04\\
400&5.417451e-04&7.075989e-04&7.744904e-05\\
800&2.275925e-04&2.600208e-04&2.522680e-05\\
1600&4.315041e-05&5.561500e-05&4.268094e-06\\
3200&2.322811e-05&2.958048e-05&1.571610e-06\\
\hline
\end{tabular}}\\ \label{table2}
\end{table}

\subsection{Example 3: image transport}
\begin{figure}[H]
\centering
\includegraphics[width=2.5 in]{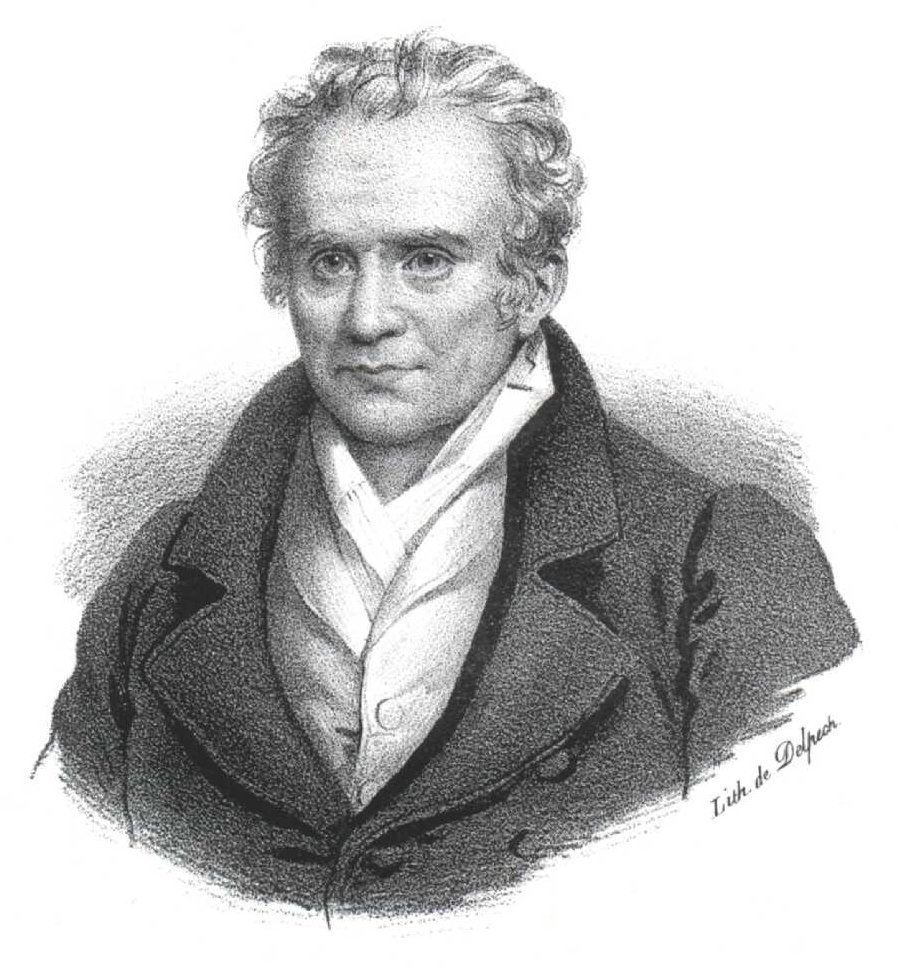}
\caption{A portrait of Gaspard Monge
(Lithography by F.S. Delpech).} \label{f-ma}
\end{figure}

The third example comes from Kawecki et al. \cite{kaw,kaw18}. We transport a bitmap image of Gaspard Monge between two domains
$\Omega=(-0.5,0.5)^{2},\Omega^{*}=\{(x,y):x^{2}+y^{2}<1\}.$ The original image is shown in Fig.\ref{f-ma}.
The mass densities $f$ and $g$ can be obtained directly from the bitmap image of Monge with the following forms:
$$f:=\left\{
       \begin{array}{ll}
         2, & \textrm{if the pixel is white}, \\
         1, & \textrm{if the pixel is black},
       \end{array}
     \right.\quad
g\equiv \frac{1}{|\Omega^{*}|}\int_{\Omega}f.
$$
\begin{figure}[H]
\begin{minipage}[t]{0.5\textwidth}
\centering
\includegraphics[width=3.0 in]{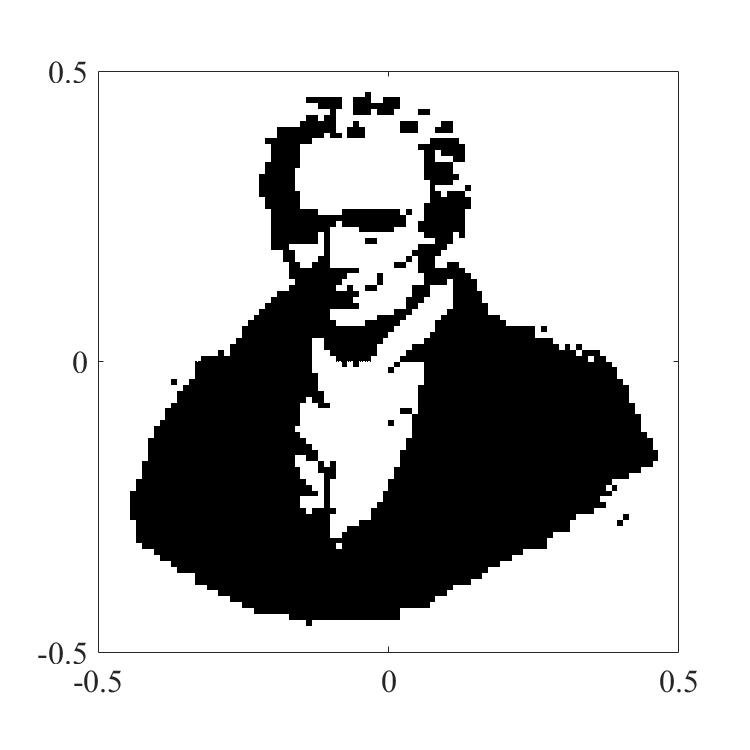}
\subfigure{(a) $100\times100$ bitmap}
\end{minipage}%
\begin{minipage}[t]{0.5\textwidth}
\centering
\includegraphics[width=3.0 in]{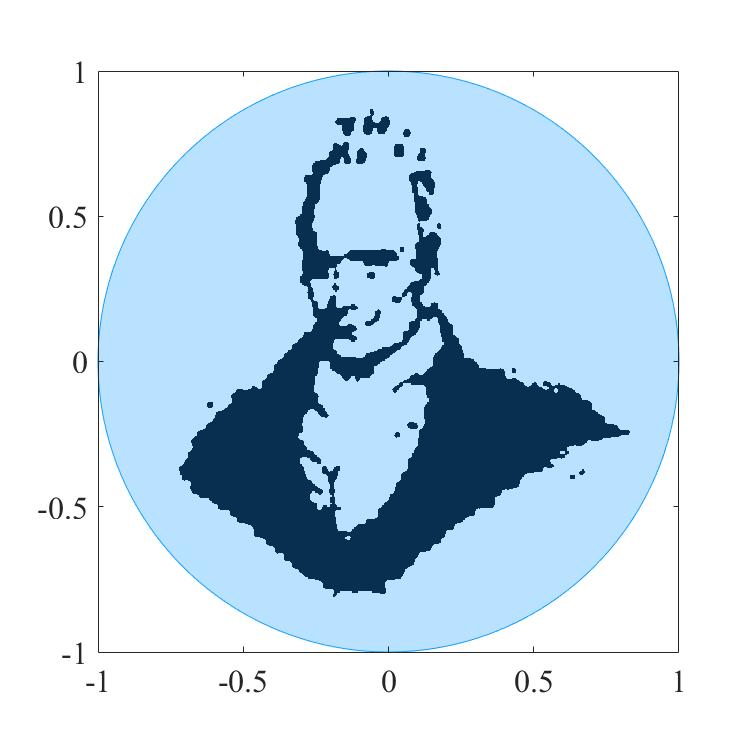}
\subfigure{(b) The obtained image}
\end{minipage}%
\caption{Transporting from a square domain to unit disk: the target image
is obtained by solving the Monge-Amp$\grave{\textrm{e}}$re equation and interpolating at $100\times100$ bitmap.} \label{t100}
\end{figure}
\begin{figure}[H]
\begin{minipage}[t]{0.5\textwidth}
\centering
\includegraphics[width=3.0 in]{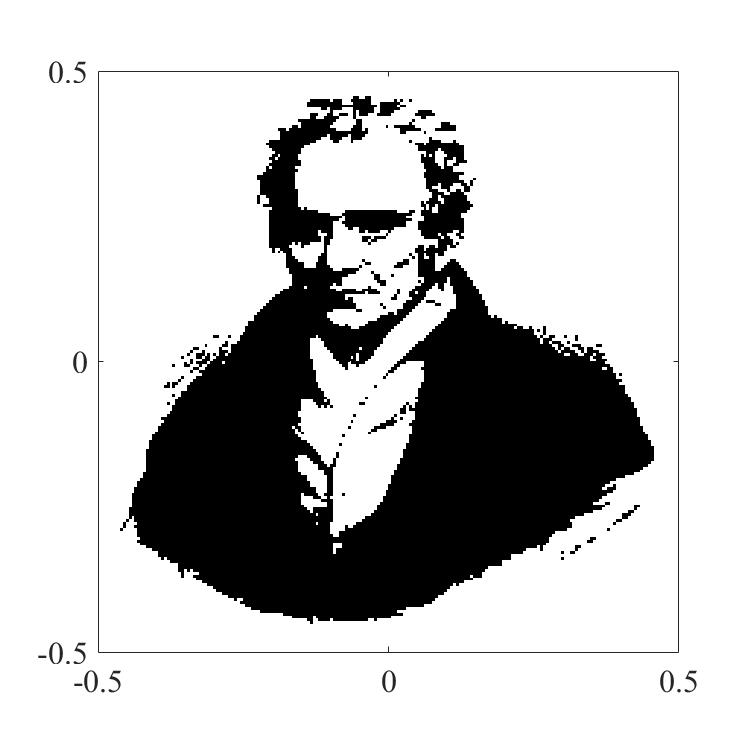}
\subfigure{(a) $200\times200$ bitmap}
\end{minipage}%
\begin{minipage}[t]{0.5\textwidth}
\centering
\includegraphics[width=3.0 in]{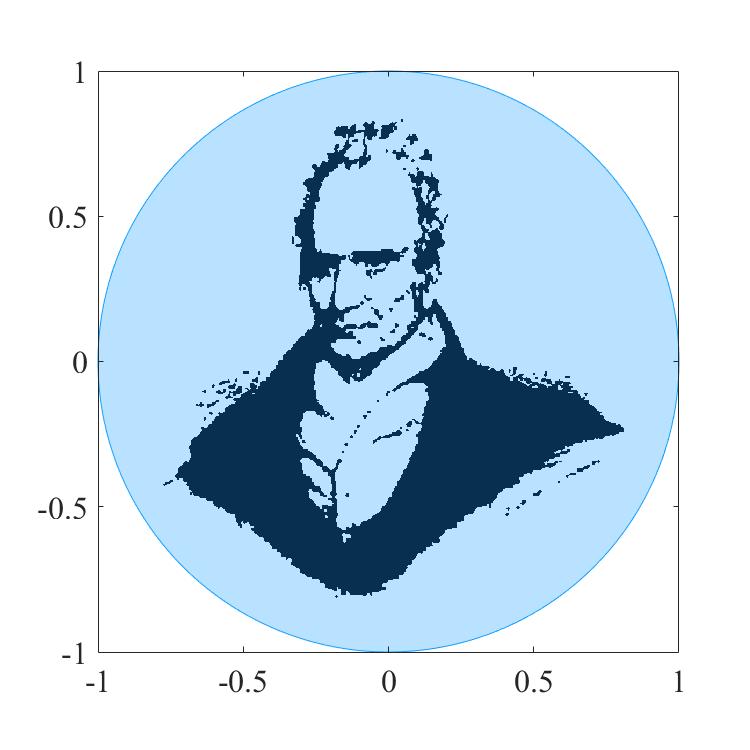}
\subfigure{(b) The obtained image}
\end{minipage}%
\caption{Transporting from a square domain to unit disk: the target image
is obtained by solving the Monge-Amp$\grave{\textrm{e}}$re equation and interpolating at $200\times200$ bitmap.} \label{t200}
\end{figure}

The source domain is partitioned by uniform grid $100\times100$ in Fig.\ref{t100}-(a) and $200\times200$ in Fig.\ref{t200}-(a), respectively.
We associate all squares of width $1/100$ or $1/200$ with corresponding pixels. In each square, a random point is generated by \emph{rand} of MATLAB and is used as collocation point. The mapping results are shown in Fig.\ref{t100}-(b) and Fig.\ref{t200}-(b), respectively.
We can observe that the white areas are expanded while the black ones are compressed. The result of Fig.\ref{t200}-(b) is comparable to that obtained through $P^{2}$ finite element with gradient recovery on $410\times410$ mesh (see Section 9.8 of Kawecki \cite{kaw18}).

\section{Conclusions}
We presented a kernel-based meshfree method for solving the Monge-Amp\textrm{$\grave{\textrm{e}}$}re equation with optimal transport boundary in the paper. To our knowledge, this is the first time kernel-based meshfree method has been used to solve this transport problem.
This method is constructed only by using scattered data and radial basis functions. It can not only effectively avoid the influence of mesh but also get rid of the
restriction of the complicated domain. It requires fewer derivatives of the basic function and has the added advantages of dealing with any irregular distribution of nodes and is very easy to implement.

The original Monge-Amp\textrm{$\grave{\textrm{e}}$}re equation (\ref{MA})-(\ref{DBC}) is a fully nonlinear equation which any two solutions differ by a constant. It has been linearized as (\ref{gl1})-(\ref{gl2}) by a Newton-Raphson method. In order to ensure uniqueness of the linearized problem (\ref{gl1})-(\ref{gl2}), we considered a modified oblique derivative problem (\ref{agl1})-(\ref{agl2}) by adding a small constant $\varepsilon>0$. Then the trial, testing, and iteration were carried out to obtain the numerical solution.
The main theoretical convergence result is Theorem \ref{mmm}. The theoretical result is
obtained with the help of the well-posedness theory of linearized PDEs (Theorem \ref{32} and Theorem \ref{33}) and
the stability of kernel-based meshfree method (Theorem \ref{coerciveness} and Theorem \ref{bound}).
However, the theoretical result is currently not yet optimal and deserve refinement. And many possibilities for enhancement and
extension need to be further studied in the future.

(1) We need to prove a more refined or optimal convergence rate in the future work. To improve error estimate, a meaningful approach is to use weak form through multiplying linearized PDEs by a testing function and integrating it over the domain (see, e.g., \cite{liu22}). In this way, we can estimate the error in some spaces with weaker smoothness. Of course, some appropriate inverse inequality and sampling inequality should be used as tools to complete this proof.

(2) We are limited to some small-scale experiments in the paper, because there are challenges in solving overdetermined
algebraic systems when the number of the scattered points increases. Hence, it is necessary to perform large-scale numerical
experiments and compare the observed convergence order with the theoretical ones of the paper.

(3) By defining the map $\bm{m}=\nabla u$, we can consider a first boundary value problem
\begin{align}
\bm{A}(\bm{x}):D\bm{m}(\bm{x})+\bm{b}(\bm{x})
\cdot\bm{m}(\bm{x})&=c(\bm{x}),\quad \textrm{for}\ \bm{x}\in\Omega,
\label{ccc1} \\[4pt]
\bm{\beta}(\bm{x})\cdot\bm{m}(\bm{x})&=\varphi(\bm{x}),\quad \textrm{for}\ \bm{x}\in\partial\Omega.
\label{ccc2}
\end{align}
We can first obtain $\bm{m}(\bm{x})$ by the kernel-based meshfree method for solving (\ref{ccc1})-(\ref{ccc2}). Then the solution
$u(\bm{x})$ can be computed by looking for a function which has $\bm{m}(\bm{x})$ as gradient in the least-squares sense (see, e.g., Section 4 of \cite{prins15}).
\section*{Declarations}
\textbf{Conflict of Interest}: The authors declared that they have no conflict of interest.

\textbf{Data Availability}: Data will be made available on request.

\textbf{Author Contributions}: The main idea originated from Zhiyong Liu. The theoretical framework was developed by
Zhiyong Liu. Haowei Liu and Qiuyan Xu implemented the code. Zhiyong Liu, Haowei Liu and Qiuyan Xu wrote the main manuscript text.

\textbf{Funding}: This work was supported by National Natural Science Foundation of China
(Nos. 12561074, 12661095).


\begin{thebibliography}{5}
\addtolength{\itemsep}{-0.4 em}
\bibitem{ad}
R.A. Adams and P. Fournier, Sobolev Spaces. Pure and Applied Mathematics, 2nd ed.; Academic
Press: New York, 2003.

\bibitem{ang}
S. Angenent, S. Haker, and A. Tannenbaum, Minimizing flows for the Monge-Kantorovich
problem, SIAM J. Math. Anal., 35 (2003), pp. 61-97.

\bibitem{arc}
R. Arcangeli, M.C.L. De Silanes, and J.J. Torrens,
Extension of sampling inequalities to Sobolev semi-norms of fractional order and derivative data,
Numer. Math., 121 (2012), pp. 587-608.

\bibitem{awa}
G. Awanou, Standard finite elements for the numerical resolution of the elliptic
Monge-Amp\textrm{$\grave{\textrm{e}}$}re equation: classical solutions, IMA J. Numer. Anal., 35 (2015), pp. 1150-1166.

\bibitem{bena00}
 J.-D. Benamou and Y. Brenier, A computational fluid mechanics solution to the Monge-Kantorovich mass transfer problem,
 Numer. Math., 84(3) (2000), pp. 375-393.

\bibitem{bena10}
J.-D. Benamou, B.D. Froese, and A.M. Oberman, Two numerical methods
for the elliptic Monge-Amp$\grave{\textrm{e}}$re equation,
ESAIM: Math. Model. Numer. Anal., 44 (2010), pp. 737-758.

\bibitem{bena14}
J.-D. Benamou and V. Duval, , Minimal convex extensions and finite difference discretisation of the quadratic
Monge-Kantorovich problem, E. J. Appl. Math., 30 (2019), pp. 1041-1078.

\bibitem{bena18}
 J.-D. Benamou and Y. Brenier, A computational fluid mechanics solution to the Monge-Kantorovich mass transfer problem,
 Numer. Math., 84(3) (2000), pp. 375-393.

\bibitem{bohmer19}
K. B$\ddot{\textrm{o}}$hmer, and R. Schaback,
A meshfree method for solving the Monge-Amp\textrm{$\grave{\textrm{e}}$}re equation,
Numer. Algorithm, 82 (2019), pp. 539-551.

\bibitem{bonn22}
G. Bonnet and J.-M. Mirebeau, Monotone discretization of the Monge-Amp\textrm{$\grave{\textrm{e}}$}re equation of optimal transport,
ESAIM: Math. Model. Numer. Anal., 56 (2022), pp. 815-865.

\bibitem{boub24}
Y. Boubendir, J. Brusca J, et al., Domain decomposition methods for the Monge-Amp$\grave{\textrm{e}}$re equation,
SIAM J. Numer. Anal., 62(4) (2024), pp. 1979-2003.

\bibitem{bre91}
Y. Brenier, Polar factorization and monotone rearrangement of vector-valued functions,  Comm. Pure
Appl. Math., 44 (1991), pp. 375-417.


\bibitem{brenner11}
S.C. Brenner, T. Gudi, M. Neilan and L.Y. Sung, $C^{0}$ penalty
methods for the fully nonlinear Monge-Amp$\grave{\textrm{e}}$re
equation, Math. Comput., 80 (2011), pp. 1979-1995.

\bibitem{brenner12}
S.C. Brenner and M. Neilan, Finite element approximation of the three dimensional
Monge-Amp$\grave{\textrm{e}}$re
equation, ESAIM: Math. Model. Numer. Anal., 46 (2012), pp. 979-1001.

\bibitem{brenner24}
S.C. Brenner, et al. A nonlinear least-squares convexity enforcing $C^{0}$ interior penalty method for the Monge-Amp$\grave{\textrm{e}}$re equation on strictly convex smooth planar domains. Communications of the American Mathematical Society, 4(14) 2024, pp. 607-640.

\bibitem{c92a}
L.A. Caffarelli, Boundary regularity of maps with convex potentials, Comm. Pure
Appl. Math., 45 (1992), pp. 1141-1151.

\bibitem{c92b}
L.A. Caffarelli, The regularity of mappings with a convex potential, J. Amer. Math.
Soc., 5 (1992), pp. 99-104.

\bibitem{c96}
L.A. Caffarelli, Boundary regularity of maps with convex potentials. II, Ann. of
Math., 144 (1996), pp. 453-496.

\bibitem{chenw21}
S. Chen, J. Liu, and X.-J. Wang, Global regularity for the Monge-Amp$\grave{\textrm{e}}$re equation with
natural boundary condition, Ann. of Math., 194 (2021), pp. 745-793.

\bibitem{dean06a}
E.J. Dean and R. Glowinski, An augmented Lagrangian approach to
the numerical solution of the Dirichlet problem for the elliptic
Monge-Amp$\grave{\textrm{e}}$re equation in two dimensions,
Electron. Trans. Numer. Anal., 22 (2006), pp. 71-96.

\bibitem{dean06b}
E.J. Dean and R. Glowinski, Numerical methods for fully nonlinear
elliptic equations of the Monge-Amp$\grave{\textrm{e}}$re type,
 Comput. Methods Appl. Mech. Engrg., 195 (2006), pp. 1344-1386.

\bibitem{dean08}
E.J. Dean and R. Glowinski, On the numerical solution of the
elliptic Monge-Amp$\grave{\textrm{e}}$re equation in dimension two:
a leastsquares approach, in Partial differential equations,
Comput. Methods Appl. Sci., 16, Springer, Dordrecht, The
Netherlands (2008), pp. 43-63.

\bibitem{de14}
G. De Philippis and A. Figalli, The Monge-Amp$\grave{\textrm{e}}$re equation and its link to optimal transportation,
Bull. Amer. Math. Soc., 51 (2014), pp. 527-580.

\bibitem{di}
G. Di Fazio and D.K. Palagachev, Oblique derivative problem for elliptic equations in non-divergence form with
VMO coefficients, Comment. Math. Univ. Carolinae, 37 (1996), pp. 537-556.
\bibitem{ev99}
L.C. Evans, Partial differential equations and Monge-Kantorovich mass transfer,
in Current Developments in Mathematics, 1997, Int. Press, Boston, MA, (1999),
pp. 65-126.

\bibitem{feng09}
X. Feng and M. Neilan, Mixed finite element methods for the fully
nonlinear Monge-Amp$\grave{\textrm{e}}$re equation based on the
vanishing moment method, SIAM J. Numer. Anal., 47 (2009), pp. 1226-1250.


\bibitem{feng11}
X. Feng and M. Neilan, Analysis of Galerkin methods for the fully
nonlinear Monge-Amp$\grave{\textrm{e}}$re equation, J. Sci.
Comput., 47 (2011), pp. 303-327.

\bibitem{figa09}
A. Figalli and G. Loeper, $C^{1}$ regularity of solutions of the Monge-Amp$\grave{\textrm{e}}$re equation
for optimal transport in dimension two, Calc. Var.,  35 (2009), pp. 537-550.


\bibitem{froe11a}
B.D. Froese and A.M. Oberman, Fast finite difference solvers for
singular solutions of the elliptic Monge-Amp$\grave{\textrm{e}}$re
equation, J. Comput. Phys., 230 (2011), pp. 818-834.


\bibitem{froe11b}
B.D. Froese and  A.M. Oberman, Convergent finite difference solvers
for viscosity solutions of the elliptic
Monge-Amp$\grave{\textrm{e}}$re equation in dimensions two and
higher, SIAM J. Numer. Anal., 49 (2011), pp. 1692-1714.

\bibitem{froe12a}
B.D. Froese, A numerical method for the elliptic Monge-Amp$\grave{\textrm{e}}$re equation with
transport boundary conditions, SIAM J. Sci. Comput., 34(3) (2012), pp. A1432-1459.

\bibitem{froe12b}
B.D. Froese, Numerical methods for the elliptic Monge-Amp$\grave{\textrm{e}}$re equation and optimal transport,
PhD thesis, Simon Fraser University, 2012.

\bibitem{gal23}
D. Gallistl and N.T. Tran, Convergence of a regularized finite element discretization of the two-dimensional
Monge-Amp$\grave{\textrm{e}}$re
equation, Math. Comput., 92(342) (2023), pp. 1467-1490.

\bibitem{gt}
D. Gilbarg and N.S. Trudinger, Elliptic Partial Differential Equations of Second Order,
Grundlehren Math. Wiss. 224, Springer, Berlin, 2001.


\bibitem{glow19}
R. Glowinski, H. Liu, S. Leung, and J. Qian, A finite element/operator-splitting method for the numerical solution of the two dimensional elliptic Monge-Amp\textrm{$\grave{\textrm{e}}$}re equation,
J. Sci. Comput., 79 (2019), pp. 1-47.

\bibitem{haber}
E. Haber, T. Rehman, and A. Tannenbaum, An efficient numerical method for the
solution of the $L_{2}$ optimal mass transfer problem, SIAM J. Sci. Comput., 32 (2010),
pp. 197-211.

\bibitem{ham}
B.F. Hamfeldt, Convergence framework for the second boundary value problem for the Monge-Amp\textrm{$\grave{\textrm{e}}$}re equation,
SIAM J. Numer. Anal., 57 (2019), pp. 945-971.

\bibitem{hon}
Y.C. Hon and R. Schaback,
On unsymmetric collocation by radial basis functions,
J. Appl. Math. Comput., 119(2001), pp. 177-186.

\bibitem{kansa86}
E.J. Kansa, Application of Hardy's multiquadric interpolation to hydrodynamics,
in Proceedings of the 1986 Annual Simulations Conference, Vol. 4, San Diego, CA, 1986, pp. 111-117.

\bibitem{kansa90a}
E.J. Kansa, Multiquadrics-a scattered data approximation scheme with applications to computational fluid-dynamics-i surface approximations and partial derivative estimates, Comput. Math. Appl., 19(1990), pp. 127-145.

\bibitem{kansa90b}
E.J. Kansa, Multiquadrics-a scattered data approximation scheme with applications to computational fluid-dynamics-ii solutions to parabolic, hyperbolic and elliptic partial differential equations, Comput. Math. Appl., 19(1990), pp. 147-161.

\bibitem{kaw}
E. Kawecki, O. Lakkis, and P. Tristan, A finite element method for the Monge-Amp\textrm{$\grave{\textrm{e}}$}re equation
with transport boundary conditions, (2018), arXiv:1807.03535.

\bibitem{kaw18}
E. Kawecki, Finite element methods for Monge-Amp$\grave{\textrm{e}}$re
type equations,
PhD thesis, University of Oxford, 2018.
\bibitem{Lai}
M.J. Lai and J. Lee,
Trivariate spline collocation methods for numerical solution to 3D Monge-Amp\textrm{$\grave{\textrm{e}}$}re equation,
J. Sci. Comput., 95 (2023): 56.

\bibitem{lak}
O. Lakkis and T. Pryer, A finite element method for nonlinear elliptic problems,
SIAM J. Sci. Comput., 35(4)(2013), pp. A2025-A2045.

\bibitem{lee}
J. Lee, A multivariate spline method for numerical solution of partial differential equations,
PhD thesis, University of Georgia, 2023.

\bibitem{liq}
Q. Li and Z. Liu, Solving the 2-D elliptic Monge-Amp\textrm{$\grave{\textrm{e}}$}re equation by a Kansa's method,
Acta Mathematicae Applicatae Sinica, English Series, 33(2) (2017), pp. 269-276.


\bibitem{lie13}
G.M. Lieberman, Oblique Derivative Problems for Elliptic Equations, World Scientific, 2013.

\bibitem{liu13a}
Z. Liu and Y. He, Solving the elliptic
Monge-Amp\textrm{$\grave{\textrm{e}}$}re equation by Kansa's method,
Eng. Anal. Bound. Elem., 37 (2013), pp. 84-88.

\bibitem{liu13b}
Z. Liu and Y. He, Cascadic meshfree method for the elliptic
Monge-Amp\textrm{$\grave{\textrm{e}}$}re equation, Eng. Anal. Bound. Elem., 37(7) (2013), pp. 990-996.

\bibitem{liu14}
Z. Liu and Y. He, An iterative meshfree method for the elliptic
Monge-Amp\textrm{$\grave{\textrm{e}}$}re equation in 2D,
Numer. Methods Partial Differential Equations, 30(5) (2014), pp. 1507-1517.


\bibitem{liu20}
Z. Liu and Q. Xu, On multiscale RBF collocation methods for solving the
Monge-Amp\textrm{$\grave{\textrm{e}}$}re equation,
Math. Probl. Eng., (2020): 1748037.


\bibitem{liu22}
Z. Liu and Q. Xu,
The reproducing kernel viewpoints of general Ritz-Galerkin approximation, Math. Notes, 112 (2022), pp. 294-302.

\bibitem{liu23}
Z. Liu and Q. Xu, $L^{2}$ error estimates of unsymmetric RBF collocation for second order quasilinear elliptic equations,
Commun. Nonlinear Sci. Numer. Simulat., 127 (2023): 107563.

\bibitem{liu25}
Z. Liu and Q. Xu, Meshfree method for solving the elliptic Monge-Amp\textrm{$\grave{\textrm{e}}$}re
equation with Dirichlet boundary, Comput. Math. Appl., 201 (2026), pp. 53-64.

\bibitem{lindsey}
M. Lindsey and Y.A. Rubinstein, Optimal transport via a Monge-Amp\textrm{$\grave{\textrm{e}}$}re optimizzatipon problem,
SIAM J. Math. Anal., 49(4) (2017), pp. 3073-3124.

\bibitem{loep}
G. Loeper and F. Rapetti, Numerical solution of the Monge-Amp\textrm{$\grave{\textrm{e}}$}re equation by a Newton's
algorithm, C. R. Math. Acad. Sci. Paris, 340(4) (2005), pp. 319-324
\bibitem{mau}
A. Maugeri and D.K. Palagachev, Boundary value problem with an oblique derivative for uniformly elliptic operators with
discontinuous coefficients, Forum Math., 10 (1998), pp. 393-405.


\bibitem{nei10}
M. Neilan, A nonconforming Morley finite element method for the fully nonlinear Monge-Amp\textrm{$\grave{\textrm{e}}$}re equation,
Numer. Math., 115(3) (2010), pp. 371--394.

\bibitem{ng24}
N.C. Nguyen and J. Peraire, Hybridizable discontinuous Galerkin methods for the two-dimensional Monge-Amp\textrm{$\grave{\textrm{e}}$}re equation. J. Sci. Comput., 100(2) (2024): 44.

\bibitem{noch19a}
R.H. Nochetto, D. Ntogkas D, and W. Zhang, Two-scale method for the Monge-Amp\textrm{$\grave{\textrm{e}}$}re equation: convergence to the viscosity solution, Math. Comput., 88(316) (2019), pp. 637-664.

\bibitem{noch19b}
R.H. Nochetto and W. Zhang, Pointwise rates of convergence for the Oliker-Prussner method for the
Monge-Amp\textrm{$\grave{\textrm{e}}$}re equation. Numer. Math., 141(1) (2019), pp. 253-288.

\bibitem{ober08}
A.M. Oberman, Wide stencil finite difference schemes for the
elliptic Monge-Amp$\grave{\textrm{e}}$re equation and functions of
the eigenvalues of the Hessian,  Discrete Contin. Dyn. Syst.
Ser. B., 10 (2008), pp. 221-238.

\bibitem{oliker}
V.I. Oliker and L.D. Prussner, On the numerical solution of the
equation $\frac{\partial^{2}z}{\partial
x^{2}}\frac{\partial^{2}z}{\partial y^{2}}-
(\frac{\partial^{2}z}{\partial x \partial y})^{2} =f$ and its
discretizations, I, Numer. Math., 54 (1988), pp. 271-293.


\bibitem{prins14}
C.R. Prins, Inverse methods for illumination optics, PhD thesis,
Eindhoven University of Technology, 2014.


\bibitem{prins15}
C.R. Prins et al., A lest-squares method for optimal transport using the Monge-Amp$\grave{\textrm{e}}$re
equation, SIAM J. Sci. Comput., 37(6) (2015), pp. B937-B961.


\bibitem{romi}
L.B. Romijn, Generated Jacobian equations in freeform optical design, PhD thesis, Eindhoven University of
Technology, 2021.

\bibitem{roo}
A.H. van Roosmalen, Advances in inverse freeform optical design, PhD thesis, Eindhoven University of
Technology, 2024.

\bibitem{sulman}
M.M. Sulman, J.F. Williams, and R.D. Russell, An efficient approach for the numerical solution of the Monge-Amp$\grave{\textrm{e}}$re
equation, Appl. Numer. Math., 61 (2011), pp. 298-307.

\bibitem{tw09}
N.S. Trudinger and X.-J. Wang, On the second boundary value problem for Monge-Amp$\grave{\textrm{e}}$re
type equations and optimal transportation, Ann. Sc. Norm. Super. Pisa
Cl. Sci., 8 (2009), pp. 143-174.
\bibitem{ur97}
J. Urbas, On the second boundary value problem for equations of Monge-Amp$\grave{\textrm{e}}$re type,
J. Reine Angew. Math., 487 (1997), pp. 115-124.


\bibitem{vi03}
C. Villani, Topics in Optimal Transportation, Grad. Stud. Math. 58, AMS, Providence, RI, 2003.

\bibitem{wlo}
J. Wloka, Partial Differential Equations, Cambridge University Press, Cambridge, UK, 1987.


\bibitem{yad}
N.K. Yadav, Monge-Amp$\grave{\textrm{e}}$re problems with non-quadratic cost function: application to freeform optics,
PhD thesis, Eindhoven University of
Technology, 2018.
\end{thebibliography}



\end{document}